\documentclass{article}
\usepackage[utf8]{inputenc}
\usepackage{amsmath,amssymb}
\usepackage{amsthm}
\usepackage{parskip}
\usepackage[margin=1in]{geometry}
\usepackage{authblk} 
\usepackage{tikz}
\usepackage{cancel}
\usepackage{graphicx}
\IfFileExists{algpseudocode.sty}{\usepackage{algorithm,algpseudocode}}{
\usepackage{float}
\floatstyle{ruled}
\newfloat{algorithm}{htbp}{loa}
\floatname{algorithm}{Algorithm}
\newcounter{pseudoline}
\newlength{\pseudoindent}
\newenvironment{algorithmic}[1][]{\small\setcounter{pseudoline}{0}\setlength{\pseudoindent}{0pt}\setlength{\parskip}{0pt}\setlength{\parindent}{0pt}}{\par}
\newcommand{\State}{\par\stepcounter{pseudoline}\noindent\makebox[1.6em][r]{\scriptsize\arabic{pseudoline}}\hspace{.5em}\hspace*{\pseudoindent}\ignorespaces}
\newcommand{\Statex}{\par\noindent\hspace*{2.1em}\hspace*{\pseudoindent}\ignorespaces}
\newcommand{\Require}{\par\noindent\textbf{Input:} }
\newcommand{\Ensure}{\par\noindent\textbf{Output:} }
\newcommand{\Comment}[1]{\quad{\itshape #1}}
\newcommand{\Return}{\textbf{return} }
\newcommand{\Call}[2]{\operatorname{#1}(#2)}
\newcommand{\For}[1]{\State\textbf{for} #1 \textbf{do}\addtolength{\pseudoindent}{1em}}
\newcommand{\While}[1]{\State\textbf{while} #1 \textbf{do}\addtolength{\pseudoindent}{1em}}
\newcommand{\If}[1]{\State\textbf{if} #1 \textbf{then}\addtolength{\pseudoindent}{1em}}
\newcommand{\Repeat}{\State\textbf{repeat}\addtolength{\pseudoindent}{1em}}
\newcommand{\Else}{\addtolength{\pseudoindent}{-1em}\State\textbf{else}\addtolength{\pseudoindent}{1em}}
\newcommand{\EndIf}{\addtolength{\pseudoindent}{-1em}\State\textbf{end if}}
\newcommand{\EndFor}{\addtolength{\pseudoindent}{-1em}\State\textbf{end for}}
\newcommand{\EndWhile}{\addtolength{\pseudoindent}{-1em}\State\textbf{end while}}
\newcommand{\Until}[1]{\addtolength{\pseudoindent}{-1em}\State\textbf{until} #1}
}
\usepackage{mathtools}
\mathtoolsset{showonlyrefs}

\usepackage{csvsimple}

\makeatletter
\def\thm@space@setup{%
  \thm@preskip=\parskip \thm@postskip=0pt
}
\makeatother

\usepackage{hyperref}
\hypersetup{
    colorlinks=true,
    linkcolor=blue,
    citecolor=darkgray
}

\newcommand{\be}{\begin{equation}}
\newcommand{\ee}{\end{equation}}

\usepackage{mathrsfs}
\usepackage{tikz}
\newtheorem{thm}{Theorem}[section]

\newtheorem{cor}{Corollary}[section]
\newtheorem{lemma}{Lemma}[section]
\newtheorem{remark}{Remark}
\theoremstyle{definition}

\newtheorem*{thm*}{Theorem}

\usepackage[colorinlistoftodos]{todonotes}

\newcommand{\e}{\varepsilon}

\newcommand{\RR}{\mathbb{R}}

\title{Asymptotic Enumeration of Morse Functions on the $2$-Sphere}

\author[3]{Bishal Dhakal}
\author[1]{Michael Epstein}
\author[2]{Erik Lundberg}
\author[2]{J.D. Mireles-James
\thanks{J.D.M.J. was partially supported by NSF grant DMS - 2307987.}
}
\affil[1]{University of Colorado Colorado Springs, mepstein@uccs.edu}
\affil[2]{Florida Atlantic University, elundber@fau.edu and jmirelesjames@fau.edu}
\affil[3]{Arizona State University, bdhakal1@asu.edu}

\begin{document}

\maketitle

\begin{abstract}
\noindent 
We determine precise asymptotics for the number of geometric equivalence classes of Morse functions on the $2$-sphere.
Our methods are complex analytic and consist of the Lagrange inversion formula, Cauchy's coefficient formula, and the saddle point method (for asymptotic analysis of contour integrals) applied to the generating function that was derived by L. Nicolaescu in the form of the inverse of an elliptic integral.
The proof uses validated interval arithmetic to certify the saddle
point and establish the local and global estimates required for
the saddle-point analysis.
Our results answer questions posed by V.I. Arnold and L. Nicolaescu.
\end{abstract}


\section{Introduction}

The goal of this paper is to determine precise asymptotics for the number of Morse functions on the two-dimensional sphere, up to diffeomorphism of the domain and range.

\subsection{Arnold's Asymptotic Enumeration Problem}

Let us begin by formulating the enumeration problem more precisely (for a more detailed discussion, we refer the reader to \cite{Nico2}).
Two Morse functions $f_1, f_2:S^2 \rightarrow \RR$ are said to be \emph{geometrically equivalent} if there exist orientation-preserving diffeomorphisms $R:S^2 \rightarrow S^2, L:\RR \rightarrow \RR$ such that $f_2 = L \circ f_1 \circ R^{-1}$. A Morse function is referred to as an \emph{excellent Morse function} if no two critical points lie on the same level set (this is a generic condition). Throughout, all Morse functions under consideration are assumed to be excellent. Let $g(n)$ denote the number of geometric equivalence classes of excellent Morse functions on the two-dimensional sphere having $n$ saddles (which is equivalent, by Morse theory, to having a total of $2n+2$ critical points).  Geometric equivalence classes are in one-to-one correspondence with so-called Morse trees (a combinatorial class defined in Section \ref{sec:prelim} below), and consequently determining $g(n)$ reduces to a problem in enumerative combinatorics \cite{Nico2}.  Specifically, we are interested in the problem of Arnold concerning \emph{asymptotic enumeration}, which reduces to a problem in analytic combinatorics.

Motivated by catastrophe theory and Hilbert's sixteenth problem on the topology of real algebraic varieties, Arnold considered enumeration of topological types of Morse functions to be of fundamental importance \cite{ArnoldH16}, and he also noted its ties to the early development of differential topology predating even the work of Morse; indeed, the problem of enumeration of geometric equivalence classes can be viewed as a precise version of a problem formulated by Cayley in 1868 asking to study the possible configurations of level curves of smooth functions.
Recent research in topological data analysis has encountered related problems when considering the fiber of the so-called persistence map, hence providing a new source of motivation for studying topological classification of smooth functions \cite{Curry}.

The analogous problem (enumeration of geometric equivalence classes) for generic smooth functions on the circle $S^1$ was completely addressed (including precise asymptotics) by Arnold \cite{ArnoldSnakes} who showed that the sequence turns out to be the classical Euler-Bernoulli number sequence.
To elaborate, the geometric equivalence classes of excellent Morse functions on $S^1$ with $2n+2$ critical points are in bijective correspondence to the so-called snakes of type $A_{2n}$ (i.e. alternating permutations of the set $\{0,1, \dots ,2n\}$). This correspondence can be described as follows: suppose that $f:S^1 \rightarrow \mathbb{R}$ is an excellent Morse function with $2n+2$ critical points. Starting from, but excluding, the point on $S^1$ where $f$ attains its global maximum, label the remaining critical points $x_0, x_1, \dots, x_{2n}$ in order as they are encountered going counterclockwise around the circle. Now define a permutation $\sigma_f$ of $\{0,1, \dots, 2n\}$ by $\sigma_f(i)=j$ if $f(x_i)$ is in position $j$ when the critical values of $f$ are put in ascending order into a list (indexed starting from 0). Then $\sigma_f$ is a snake of type $A_{2n}$, and moreover, if $\sigma_g$ is the snake associated to another excellent Morse function on $S^1$, then $\sigma_f = \sigma_g$ if and only if $f$ and $g$ are geometrically equivalent. If we let $g_n$ be the number of geometric equivalence classes of excellent Morse functions on $S^1$ (i.e. the number of alternating permutations on a set of size $2n+1$) and $g(t) = \displaystyle \sum_{n \geq 0} g_n\frac{t^{2n+1}}{(2n+1)!}$, it follows from a classical (1879) result of Andr{\'e} \cite{andre1879} that $g(t) = \tan(t)$.  It then follows from classical asymptotics for the coefficients of the tangent function that
\be\label{eq:S1asymp}
g_n = \left(\dfrac{4}{\pi}+o(1)\right)\left(\dfrac{2}{\pi}\right)^{2n+1}(2n+1)!.
\ee

The goal of the current paper is to establish for the case of the sphere $S^2$ an asymptotic result analogous to \eqref{eq:S1asymp}, solving the following problem that was posed (and discussed at length) by V.I. Arnold \cite{Arnold}.

\noindent {\bf Arnold's Problem.}
Determine asymptotics as $n \rightarrow \infty$ for the number $g(n)$ of geometric equivalence classes of excellent Morse functions on the sphere $S^2$ with $n$ saddles (i.e., $2n+2$ critical points).

Toward addressing this problem Arnold utilized a random graph model to conjecture that the following limit exists
\be\label{eq:limitexists} \text{(Arnold's conjecture)} \quad \lim_{n \rightarrow \infty} \frac{g(n)}{n^2 g(n-1)} > 0,\ee
and he further speculated on the actual value of the limit, sketching an argument in favor of the value $9/4$ based on what he referred to as ``ergodic'' conjectures regarding his random graph heuristic.  
As a particular consequence of the existence and positivity of the limit \eqref{eq:limitexists} (regardless of its value), 
it follows that the coarse logarithmic-scale asymptotic is given by $\log g(n) \sim 2 n \log n$, i.e., \eqref{eq:limitexists} implies the following much weaker statement that Arnold separately framed as a conjecture:
\be\label{eq:logarithmic}
\text{(Arnold's log-scale conjecture)} \quad \quad \lim_{n \rightarrow \infty} \frac{\log g(n)}{n \log n} = 2.
\ee
In support of this conjecture, Arnold proved that
$g(n)\leq n^{2n}$ for every $n\geq3$
\cite[Theorem~3]{Arnold}.
L. Nicolaescu developed a generating function for $g(n)$ and obtained a lower bound that, together with Arnold's upper bound, confirmed Arnold's logarithmic-scale conjecture \cite{Nico1}, \cite{Nico2}.
Nicolaescu also conjectured \cite[Remark 3.1(a)]{Nico1} the improvement 
\be\label{eq:NicUB}
\text{(Nicolaescu's upper bound conjecture)} \quad \quad g(n) < (2n+1)!, \qquad n\geq 1,
\ee
on Arnold's upper bound.

While Nicolaescu's proof of \eqref{eq:logarithmic} represents a significant step of progress, note that in the realm of asymptotics, taking the logarithm can swallow a lot of information, and in practice this is especially true of sequences, like $g(n)$, that grow super-exponentially.
For instance (at the risk of belaboring the point), the sequences $n^{2n}$ and $(2n+1)!$ appearing in Arnold's upper bound and Nicolaescu's conjectured improvement, respectively, have the same logarithmic-scale asymptotic, even though $n^{2n}$ is larger than $(2n+1)!$ by an exponentially growing factor (not to mention the additional ``pre-exponential'' factor required for expressing their precise asymptotic relationship), and as we shall see Nicolaescu's proposed upper bound can in turn be improved by an exponential factor.

Concerning the precise asymptotic, Nicolaescu \cite[Remark 3.1(b)]{Nico1} asked whether there are real constants $a,b,c$ such that 
$$\log g(n) = 2n \log n + a n + b \log n + c + O(n^{-1}). $$
While expressed in logarithmic form, note that this level of refinement goes well beyond the logarithmic scale and is equivalent to the following asymptotic statement (with $A=e^a, B = e^c$)
\be\label{eq:NicAsymp}
\text{(Nicolaescu's asymptotic conjecture)} \quad
g(n) = B n^b A^n n^{2n}\bigl(1+O(n^{-1})\bigr),
\quad n\to\infty.
\ee


An earlier treatment of this problem appears in the first author's doctoral dissertation~\cite{Dhakal2023}.
In this paper, we provide precise asymptotics completely addressing Arnold's Problem, see Theorem \ref{thm:main}.  In particular, we confirm Arnold's conjecture on the existence of the limit \eqref{eq:limitexists} and compute its value which is approximately $3.079$, see Corollary \ref{cor:lim}.  Arnold's random-graph heuristic gave the value $9/4$.  Our results also confirm a precise version of Nicolaescu's conjecture \eqref{eq:NicAsymp} about the structure of the asymptotic, although we note that it turns out the power-law factor $n^b$ is not needed, i.e., $b=0$, see Corollary \ref{cor:asymp}.  Additionally, we confirm (and strengthen by an exponentially decaying factor) Nicolaescu's conjectured upper bound \eqref{eq:NicUB}, see Theorem \ref{thm:bound}.

Which is larger, the number of (geometrically distinct) Morse functions on the sphere $S^2$ or on the circle $S^1$?  It follows from the above-mentioned previous results of Arnold and Nicolaescu that both sequences increase super-exponentially and share the same log-scale asymptotic.  Finite tables of numerical values suggest Morse functions on the sphere are more plentiful.
Comparing our asymptotic results to those of Arnold obtained for the circle, we observe that the number of Morse functions with $2n+2$ critical points on the sphere $S^2$ indeed grows more rapidly (by an exponentially growing factor) than for the case of the circle $S^1$; compare the base $\rho \approx 0.769867$ in the exponential factor $\rho^n$ appearing in the asymptotic \eqref{eq:main} to the base $4/\pi^2 \approx 0.4052847 $ appearing in the exponential factor $(4/\pi^2)^n$ in \eqref{eq:S1asymp}.

Arnold also considered enumeration of Morse functions on the torus
\cite{Arnold,ArnoldH16}. More generally, let $g_h(n)$ denote the number
of geometric equivalence classes of excellent Morse functions with $n$
saddles on a closed connected oriented surface $\Sigma$ of genus $h$.
Our estimates show that the logarithmic asymptotic \eqref{eq:logarithmic}
for the sphere extends to every fixed genus: $\log g_h(n)\sim 2n\log n$
as $n\to\infty$.  See Corollary \ref{cor:fixed-genus} for a more precise asymptotic.

A  natural direction for further research, also proposed by Arnold \cite{Arnold}, is to study geometric equivalence classes of excellent Morse functions on $S^N$ for $N>2$, with a prescribed number of critical points.  
For fixed $N>2$, let $a_N(m)$ denote the number of geometric equivalence
classes with $m$ critical points. In dimensions for which these counts
are finite, does $\log a_N(m)\sim m\log m$ as $m\to\infty$ through
admissible values?
 Concerning the associated generating functions, it is irresistible to speculate, since we go from an elementary function ($N=1$) to a description through elliptic integrals (for $N=2$), that hyperelliptic integrals associated with curves of genus larger than one may arise for $N>2$.  In that case, the methods presented here would offer a possible approach for coefficient analysis of such generating functions using the Lagrange inversion formula and saddle point method supported by rigorous numerical analysis of the corresponding hyperelliptic integral.

\begin{table}[h]
    \centering
    \begin{tabular}{l l}%
    \centering
    $n$ & $g(n)$
    \begin{filecontents*}{enumerate.csv}
    $n$,$g(n)$
    0,1
    1,2
    2,19
    3,428
    4,17746
    5,1178792
    6,114892114
    7,15465685088
    8,2750970320776
    9,625218940868432
    10,176816078759177584
    11,60910324282361987648
    12,25113805147553980835056
    13,12212353714587611449244672
    14,6917124808713946809886050304
    15,4514665623710232671862602436608
    16,3363915462162586714378846706782336
    17,2838107164315848864460951287674016512
    18,2691744979497951915668098577282348401024
    19,2851427925356935361594678565400752297747968
    20,3354342056148133626227001031243042878256815616
    21,4359231176941042235011678811271388969514360317952
    22,6229084848073482419623286068476501961420511382751744
    23,9745158172998869347273351035233720792621256920766537728
    24,16626578163837734518322187402799426121888125926763564112896
    25,30825200049228119281849798633729065495736534579445666302932992
    %26,61895860132799045619483110021141468512278144517158176254998974464
    %27,134197171855602304037217946485783456675694439651440386355963149221888
%    28,313272470672228125287284525172606016144544341886147306229901110126002176
    %29,785337844827462414104119748969791930347922147066666111238256275622360645632
    %30,2109030543328876074002847500863983659968924706788469684862962930200514360541184
\end{filecontents*}
\csvreader[head to column names]{enumerate.csv}{}
    {\\\csvcoli&\csvcolii}
    \end{tabular}
    \caption{The first several values of $g(n)$.  The superexponential growth is reflected in the number of digits which grows at an increasing rate.}
    \label{table:g}
\end{table}


\subsection{Morse functions, Morse trees, and Nicolaescu's generating function}
\label{sec:prelim}
Let us elaborate on the correspondence between geometric equivalence
classes of excellent Morse functions on $S^2$ and Morse trees.
Following \cite[Definition~3.2]{Nico2}, a \emph{Morse tree} of order $n$
is a tree whose vertices are labeled by $1,\ldots,2n+2$, each having
degree one or three, such that every degree-three vertex has at least
one neighbor with a smaller label and at least one with a larger label.

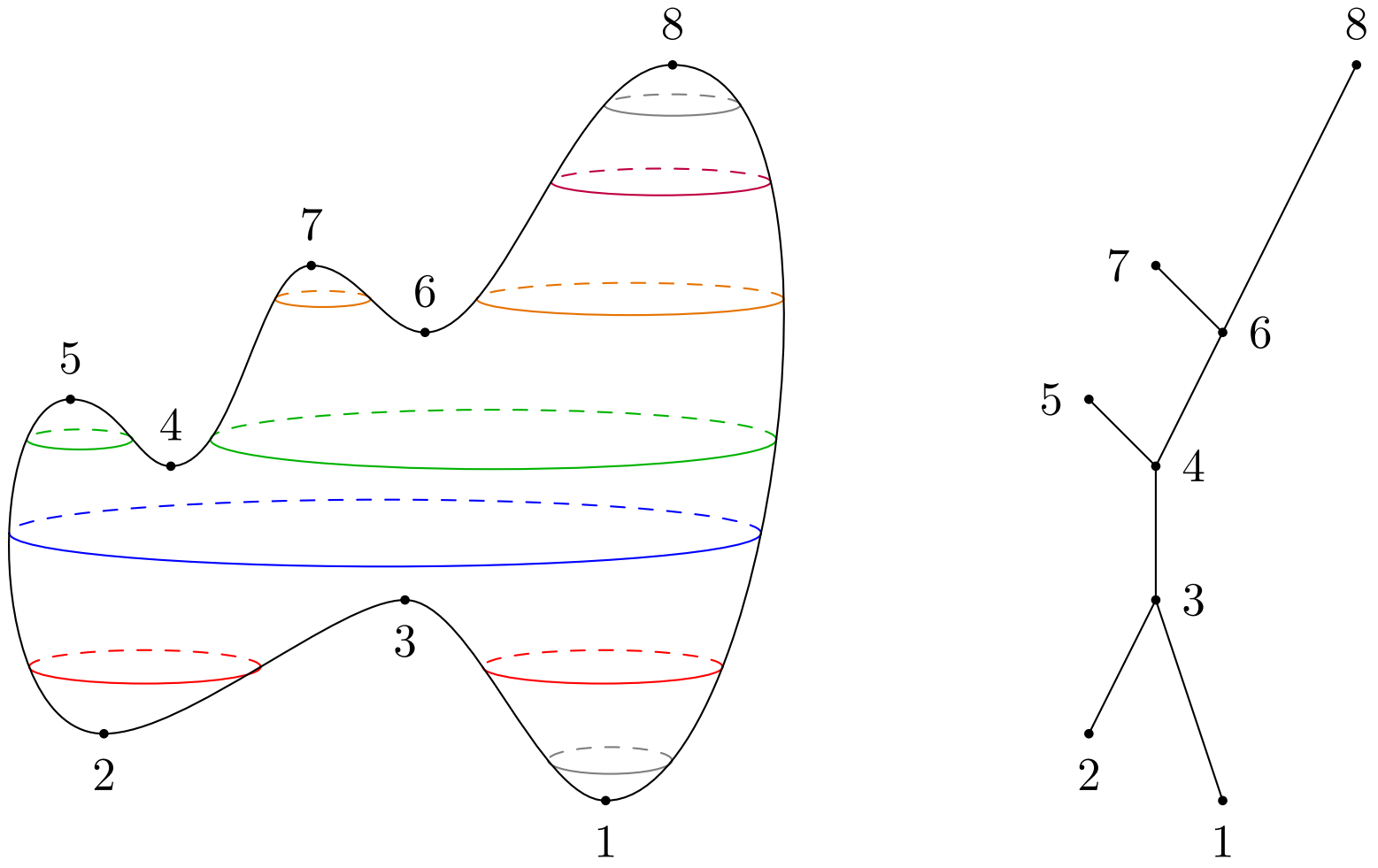
\begin{figure}[t!]
\centering
\begin{tikzpicture}[scale=0.5,line cap=round,line join=round]
  \draw[dashed,gray] (10.99255,1.6) arc[start angle=0,end angle=180,x radius=0.92698,y radius=0.2];
  \draw[gray] (10.99255,1.6) arc[start angle=0,end angle=-180,x radius=0.92698,y radius=0.2];
  \draw[dashed,red] (4.84375,3) arc[start angle=0,end angle=180,x radius=1.73046,y radius=0.25];
  \draw[red] (4.84375,3) arc[start angle=0,end angle=-180,x radius=1.73046,y radius=0.25];
  \draw[dashed,red] (11.74810,3) arc[start angle=0,end angle=180,x radius=1.79361,y radius=0.25];
  \draw[red] (11.74810,3) arc[start angle=0,end angle=-180,x radius=1.79361,y radius=0.25];
  \draw[dashed,blue] (12.32308,5) arc[start angle=0,end angle=180,x radius=5.61998,y radius=0.5];
  \draw[blue] (12.32308,5) arc[start angle=0,end angle=-180,x radius=5.61998,y radius=0.5];
  \draw[dashed,green!70!black] (2.93032,6.4) arc[start angle=0,end angle=180,x radius=0.79306,y radius=0.15];
  \draw[green!70!black] (2.93032,6.4) arc[start angle=0,end angle=-180,x radius=0.79306,y radius=0.15];
  \draw[dashed,green!70!black] (12.55083,6.4) arc[start angle=0,end angle=180,x radius=4.22974,y radius=0.4441231896357004];
  \draw[green!70!black] (12.55083,6.4) arc[start angle=0,end angle=-180,x radius=4.22974,y radius=0.4441231896357004];
  \draw[dashed,orange!90!black] (6.48750,8.5) arc[start angle=0,end angle=180,x radius=0.71480,y radius=0.12];
  \draw[orange!90!black] (6.48750,8.5) arc[start angle=0,end angle=-180,x radius=0.71480,y radius=0.12];
  \draw[dashed,orange!90!black] (12.66156,8.5) arc[start angle=0,end angle=180,x radius=2.29375,y radius=0.24084347351897673];
  \draw[orange!90!black] (12.66156,8.5) arc[start angle=0,end angle=-180,x radius=2.29375,y radius=0.24084347351897673];
  \draw[dashed,purple] (12.46818,10.25) arc[start angle=0,end angle=180,x radius=1.64131,y radius=0.2];
  \draw[purple] (12.46818,10.25) arc[start angle=0,end angle=-180,x radius=1.64131,y radius=0.2];
  \draw[dashed,gray] (12.01419,11.4) arc[start angle=0,end angle=180,x radius=1.01731,y radius=0.16];
  \draw[gray] (12.01419,11.4) arc[start angle=0,end angle=-180,x radius=1.01731,y radius=0.16];
  \draw (2,7)
    .. controls (2.75,7) and (3,6) .. (3.5,6)
    .. controls (4.5,6) and (4.8,9) .. (5.6,9)
    .. controls (6.3,9) and (6.7,8) .. (7.3,8)
    .. controls (8.5,8) and (9.5,12) .. (11,12)
    .. controls (14,12) and (12.5,1) .. (10,1)
    .. controls (9,1) and (8,4) .. (7,4)
    .. controls (6,4) and (3.75,2) .. (2.5,2)
    .. controls (0.7,2) and (0.7,7) .. (2,7) -- cycle;
  \fill (10,1) circle (2pt) node[below=2pt] {$ 1 $};
  \fill (2.5,2) circle (2pt) node[below=2pt] {$ 2 $};
  \fill (7,4) circle (2pt) node[below=2pt] {$ 3 $};
  \fill (3.5,6) circle (2pt) node[above=2pt] {$ 4 $};
  \fill (2,7) circle (2pt) node[above=2pt] {$ 5 $};
  \fill (7.3,8) circle (2pt) node[above=2pt] {$ 6 $};
  \fill (5.6,9) circle (2pt) node[above=2pt] {$ 7 $};
  \fill (11,12) circle (2pt) node[above=2pt] {$ 8 $};
\end{tikzpicture}\hspace{1cm}
\begin{tikzpicture}[scale=0.5,line cap=round,line join=round]
  \draw (3,1) -- (2,4) -- (2,6) -- (3,8) -- (5,12);
  \draw (1,2) -- (2,4);
  \draw (2,6) -- (1,7);
  \draw (3,8) -- (2,9);
  \fill (3,1) circle (2pt) node[below=2pt] {$ 1 $};
  \fill (1,2) circle (2pt) node[below=2pt] {$ 2 $};
  \fill (2,4) circle (2pt) node[right=2pt] {$ 3 $};
  \fill (2,6) circle (2pt) node[right=2pt] {$ 4 $};
  \fill (1,7) circle (2pt) node[left=2pt] {$ 5 $};
  \fill (3,8) circle (2pt) node[right=2pt] {$ 6 $};
  \fill (2,9) circle (2pt) node[left=2pt] {$ 7 $};
  \fill (5,12) circle (2pt) node[above=2pt] {$ 8 $};
\end{tikzpicture}
\caption{A height function on the sphere and its associated Morse tree.
The critical points are labeled in increasing order of critical value.}
\label{fig:morse-tree}
\end{figure}

The correspondence is obtained through the Reeb graph
\cite[Section~2]{Michalak}: collapse each connected component of each
level set of an excellent Morse function $f:S^2\to\mathbb{R}$ to a point.
In the case of the sphere, the resulting graph is a tree whose vertices
correspond to the critical points of $f$, labeled in increasing order
of critical value. Extrema give vertices of degree one, while saddles
give vertices of degree three, yielding a Morse tree; see
Figure~\ref{fig:morse-tree}. Conversely, every Morse tree can be realized
by an excellent Morse function on $S^2$, by fitting together disks at
extrema, pairs of pants at saddles, and cylinders along edges.
Two such functions are geometrically equivalent if and only if their
Morse trees are isomorphic by a label-preserving isomorphism
\cite[Theorem~3.3]{Nico2}.
Thus, $g(n)$ counts isomorphism classes of Morse trees with $n$
degree-three vertices.

In \cite[Sec. 6]{Nico2}, Nicolaescu derived an exponential generating function $\xi(t)$ for enumerating the geometric equivalence classes of Morse functions on the 2-sphere. Starting with a two-parameter recurrence relation for enumerating isomorphism classes of Morse trees, he is able to derive the following first-order quasilinear partial differential equation
\be \label{eq:pde}
-(1+u\xi +\frac{1}{2}u^2)\partial_u \xi + \partial_v \xi = \frac{1}{2}\xi^2+u\xi +1, \ \xi(u,0)=0
\ee
to which the method of characteristics may be applied. Here the function $\xi(u,v)$ satisfies
\be \label{eq:BGF}
\xi(u,v) = \sum_{n+1 \geq m \geq 1} F_n(m) \frac{u^{m-1}v^{2n-m+2}}{(m-1)!\cdot (2n-m+2)!},
\ee
where $F_n(m)$ is the number of isomorphism classes of Morse trees with $2n+2$ vertices and whose lowest $m$ vertices are local minima. The desired univariate generating function $\xi(t)$ is then given by $\xi(t) = \xi(0,t)$, and it is shown that $\xi(0,\theta(s))=s$ where $\theta$ is as given below, thereby establishing the following theorem.

\begin{thm}[Nicolaescu]\label{thm:Liviu}
Denote by $g(n)$ the number of geometric equivalence classes of Morse functions on the $2$-sphere with $n$ saddle points, and set
\be\label{eq:xi}
\xi(t) = \sum_{n \geq 0} g(n) \frac{t^{2n+1}}{(2n+1)!}.
\ee
Then $\xi(t)$ is the compositional inverse of the function
$$\theta(s) = s\int_0^1 \frac{1}{\sqrt{(1-s^2x^2/2)^2+2s^2x}} dx.$$
\end{thm}

\subsection{Statement of results}

In order to state our results, let us define the function
\be\label{eq:H} 
H(r) = 
\left( \int_{0}^1 \frac{1}{\sqrt{(x^4/4)r^2 + (2x-x^2)r+1}} dx\right)^{-1}.
\ee

\begin{thm}[Morse function enumeration]\label{thm:main}
The number $g(n)$ of geometric equivalence classes of Morse functions on the $2$-sphere
with $n$ saddle points
satisfies the following asymptotic.
\be\label{eq:main}
g(n) = (2n+1)!\,\rho^n \frac{C}{n^{3/2}}
\bigl(1+O(n^{-1})\bigr),
\quad \text{as } n\to\infty,
\ee
where the constants
\[
  \rho\in[0.7698671419288,\,0.7698671419299],
  \qquad C\in[1.8970764582530,\,1.8970764583204]
\]
are defined as follows.
$$\rho := \frac{H(r_0)^2}{r_0}, $$
where $r_0$ is the positive solution near $16.33636$, validated in Lemma~\ref{lemma:saddlepoint}, of the
saddle-point equation 
\be \label{eq:saddle}
\frac{d}{dr} \left( 2 \log H(r) - \log r \right) = 0,
\ee
and 
$C := \frac{H(r_0)}{2r_0} \left( 2 \pi \frac{d^2 \log (H(r)^2/r)}{dr^2}   \rvert_{r=r_0} \right)^{-1/2}$.
\end{thm}

\begin{cor}[Arnold's conjectured limit] \label{cor:lim}
With $g(n)$ defined as above, we have
\be\label{eq:limit}
\lim_{n \rightarrow \infty} \frac{g(n)}{n^2 g(n-1)} = 4 \rho, 
\ee
with $\rho \approx 0.769867$ defined as in the statement of Theorem \ref{thm:main}.
\end{cor}

\begin{cor}[Alternative form of the asymptotic]\label{cor:asymp}
With $g(n)$ defined as above, we have
\be\label{eq:alt}
g(n) = 4\sqrt{\pi}\,C
\left(\frac{4\rho}{e^2}\right)^n n^{2n}
\bigl(1+O(n^{-1})\bigr),
\quad \text{as } n\to\infty,
\ee
with $\rho \approx 0.769867$ and $C \approx 1.897076$ defined as in the statement of Theorem \ref{thm:main}.
\end{cor}

\begin{remark}
Expressing \eqref{eq:alt} in logarithmic form, we have
$$\log g(n) = 2n \log n + a n + b \log n + c + O(n^{-1}), $$
with $a = \log (4 \rho) - 2  \approx -0.8752$, $b = 0$, $c=\log(4C\sqrt{\pi})\approx 2.599$.
This addresses the question of Nicolaescu in the form it is stated in \cite[Remark 3.1(b)]{Nico1}.
\end{remark}

\begin{thm}[Non-asymptotic bound]\label{thm:bound}
With $g(n)$ defined as above, we have
\be\label{eq:saddlebound}
g(n) \leq r_0 \sqrt{\rho} \rho^n (2n)!, \quad \text{for all integers } n\geq0,
\ee
where $r_0\approx16.33636$ and $\rho\approx0.769867$
are defined in Theorem~\ref{thm:main}.
\end{thm}

\begin{remark}\label{rem:nic-upper}
Theorem~\ref{thm:bound} confirms Nicolaescu's conjectured
upper bound $g(n)<(2n+1)!$ for $n\geq1$
\cite[Remark~3.1(a)]{Nico1}.
Indeed, using $r_0\sqrt{\rho}<15$ and $\rho<77/100$,
we obtain
\[
\frac{g(n)}{(2n+1)!}
\leq\frac{r_0\sqrt{\rho}}{2n+1}\rho^n
<\frac{15}{2n+1}\left(\frac{77}{100}\right)^n<1
\qquad(n\geq3),
\]
while $g(1)=2<3!$ and $g(2)=19<5!$.
Our bound improves the conjectured estimate by an
exponentially decaying factor, but does not supply
the purely combinatorial proof requested by Nicolaescu.
\end{remark}


\subsection{Enumeration on surfaces of fixed genus}
\label{sec:fixed-genus}

Arnold also considered Morse functions on the torus \cite{ArnoldH16},
reporting counts of $1$, $16$, and $550$ for two, three, and four
saddles, respectively \cite{Arnold}. Let $g_h(n)$ denote the number of
geometric equivalence classes of excellent Morse functions with $n$
saddles on a closed connected orientable surface $\Sigma_h$ of genus $h$.
As in the sphere case, we allow all orientation-preserving diffeomorphisms
of the surface and of $\mathbb R$. Thus $g_0(n)=g(n)$. By the Morse
relation, the number of extrema is $n+2-2h$, so the total number of
critical points is $2n+2-2h$.

\paragraph{Morse graphs.}
A \emph{Morse graph of genus $h$ and order $n$} is a connected
multigraph of cycle rank $h$ whose vertices are labeled by
$1,\ldots,2n+2-2h$. Each vertex has degree one or three, and every
degree-three vertex has at least one neighbor with a smaller label
and at least one with a larger label. Each edge joins two distinct
vertices, but the same pair of vertices may be joined by more than
one edge. We direct each edge from its smaller to its larger label
and require graph isomorphisms to preserve the labels. For $h=0$
this is precisely a Morse tree of order $n$ as defined in
Section~\ref{sec:prelim}.

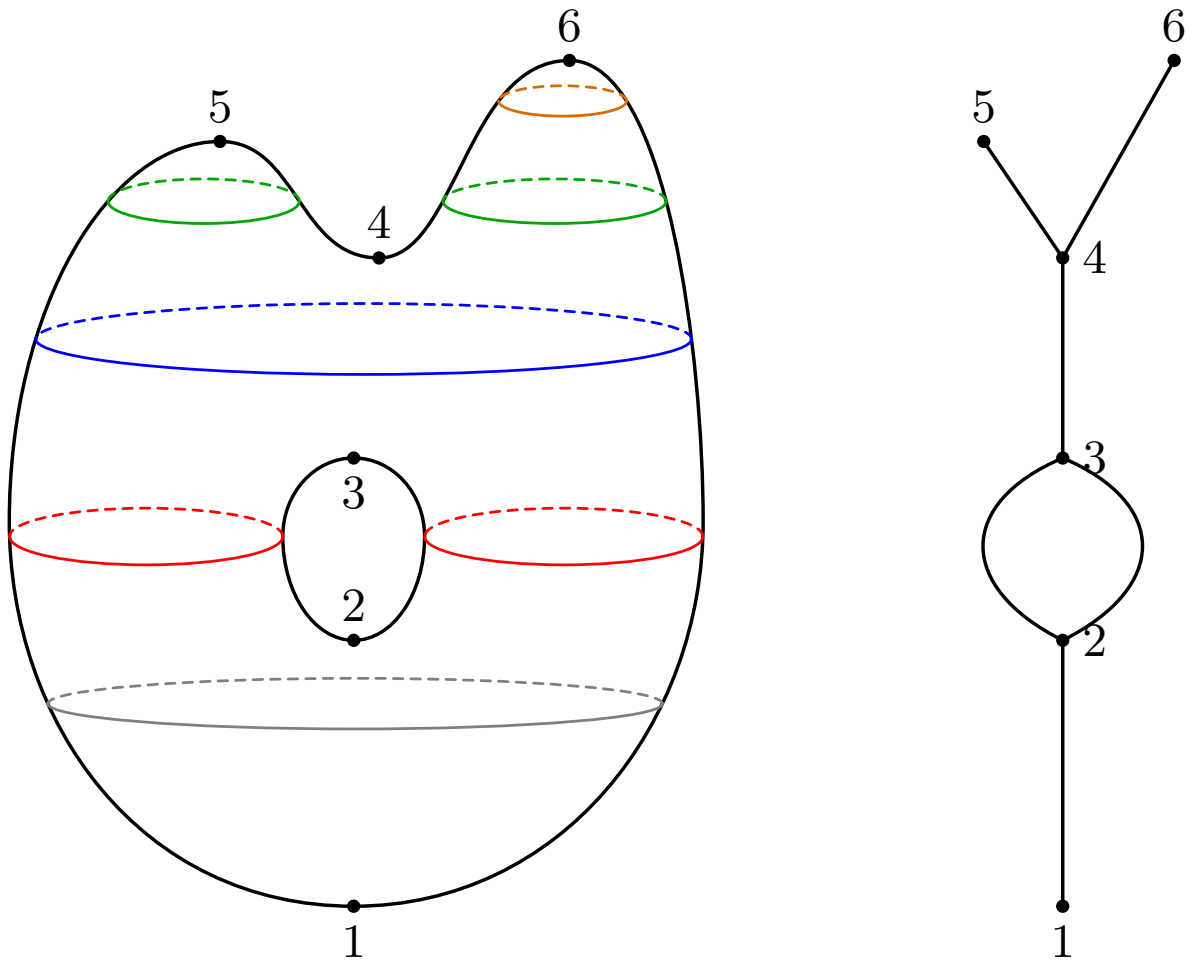
\begin{figure}[htbp]
\centering
\begin{tikzpicture}[x=.67cm,y=.67cm,line cap=round,line join=round,
  outline/.style={black,line width=.65pt},
  ring/.style={line width=.52pt},
  back/.style={dash pattern=on 1.8pt off 1.5pt},
  every node/.style={font=\small,inner sep=1.5pt}]
\draw[outline] (0,0)
  .. controls (-2.1,0) and (-3.4,1.8) .. (-3.4,3.8)
  .. controls (-3.4,5.9) and (-2.42,7.55) .. (-1.32,7.55)
  .. controls (-0.55,7.55) and (-0.55,6.4) .. (0.25,6.4)
  .. controls (1.02,6.4) and (1.1,8.35) .. (2.13,8.35)
  .. controls (3.1,8.35) and (3.45,5.4) .. (3.45,3.8)
  .. controls (3.45,1.8) and (2.05,0) .. (0,0)
;
\draw[outline] (.7,3.65)
  arc[start angle=0,end angle=180,x radius=.7,y radius=.775]
  arc[start angle=180,end angle=360,x radius=.7,y radius=1.025] -- cycle;
\def\levelring#1#2#3#4#5{%
  \draw[ring,back,#5] ({#1+#3},#2) arc[start angle=0,end angle=180,x radius=#3,y radius=#4];
  \draw[ring,#5] ({#1+#3},#2) arc[start angle=0,end angle=-180,x radius=#3,y radius=#4];}
\levelring{0.0138}{2.00}{3.0336}{0.25}{gray}
\levelring{-2.0488}{3.65}{1.3488}{0.28}{red}
\levelring{2.0737}{3.65}{1.3737}{0.28}{red}
\levelring{0.0978}{5.60}{3.2370}{0.35}{blue}
\levelring{-1.4806}{6.96}{0.9446}{0.22}{green!65!black}
\levelring{1.9829}{6.96}{1.1019}{0.22}{green!65!black}
\levelring{2.0627}{7.95}{0.6315}{0.15}{orange!85!black}
\foreach \x/\y/\n/\pos in {0/0/1/below,0/2.625/2/above,0/4.425/3/below,
  .25/6.4/4/above,-1.32/7.55/5/above,2.13/8.35/6/above}
  \fill (\x,\y) circle[radius=1.25pt] node[\pos=2pt] {$\n$};
\begin{scope}[shift={(7,0)}]
  \draw[outline] (0,0)--(0,2.625)
     .. controls (-1.05,3.15) and (-1.05,3.98) .. (0,4.425)
     --(0,6.4)--(-.78,7.55);
  \draw[outline] (0,2.625) .. controls (1.05,3.15) and (1.05,3.98) .. (0,4.425);
  \draw[outline] (0,6.4)--(1.1,8.35);
  \foreach \x/\y/\n/\pos in {0/0/1/below,0/2.625/2/right,0/4.425/3/right,
    0/6.4/4/right,-.78/7.55/5/above,1.1/8.35/6/above}
    \fill (\x,\y) circle[radius=1.25pt] node[\pos=2pt] {$\n$};
\end{scope}
\end{tikzpicture}
\caption{A height function on the torus and its Morse graph. Between saddles
$2$ and $3$, the two components of a regular level give the two parallel
edges. Above saddle $4$, the two components lead to distinct maxima.}
\label{fig:torus-morse-graph}
\end{figure}

The Morse graph of a function on $\Sigma_h$ is its Reeb graph with
each critical value replaced by its rank. Its leaves correspond to
extrema, its degree-three vertices to saddles, and its cycle rank is
$h$ \cite[Lemma~3.2(1) and Proposition~3.3]{Michalak}; see
Figure~\ref{fig:torus-morse-graph}. Conversely, every such graph is
realizable, and two functions are geometrically equivalent exactly when
their Morse graphs are isomorphic (see \cite[Remark~5.7]{Michalak}
for the classification by ordered Reeb graphs). In the smooth oriented
setting, one realizes the graph by joining disks at extrema and pairs
of pants at saddles by cylinders along the edges. To compare two
realizations, first match their critical values by an increasing
diffeomorphism of $\mathbb R$. The corresponding vertex pieces can
then be matched by orientation-preserving diffeomorphisms respecting
the height functions; their boundary maps extend over the intervening
cylinders since orientation-preserving circle diffeomorphisms are isotopic.

\begin{thm}[Sandwich estimate]\label{thm:genus-sandwich}
For integers $h\geq 0$ and $n\geq 2h$,
\begin{equation}\label{eq:genus-sandwich}
  g(n-2h)\leq g_h(n)\leq g(n).
\end{equation}
\end{thm}

We prove Theorem~\ref{thm:genus-sandwich} in
Section~\ref{sec:genus-sandwich-proof}. Together with
Theorem~\ref{thm:main}, it gives the following extension of
\eqref{eq:logarithmic}.

\begin{cor}[Logarithmic asymptotics at fixed genus]\label{cor:fixed-genus}
For each fixed $h\geq 0$,
\[
  \log g_h(n)\sim 2n\log n \qquad (n\to\infty).
\]
More precisely, with $\rho$ as in Theorem~\ref{thm:main},
\[
  \log g_h(n)
  =2n\log n+\bigl(\log(4\rho)-2\bigr)n+O_h(\log n).
\]
In particular,
\[
  \lim_{n\to\infty}\left(\frac{g_h(n)}{g(n)}\right)^{1/n}=1,
  \qquad
  \lim_{n\to\infty}\left(\frac{g_h(n)}{(2n)!}\right)^{1/n}=\rho.
\]
\end{cor}

\begin{proof}
For fixed $h$, the sphere asymptotic \eqref{eq:main} gives
\[
  \frac{g(n-2h)}{g(n)}
  \sim \rho^{-2h}\frac{(2n-4h+1)!}{(2n+1)!}
  \sim \rho^{-2h}(2n)^{-4h}.
\]
Dividing \eqref{eq:genus-sandwich} by $g(n)$ and taking logarithms
therefore gives $\log g_h(n)=\log g(n)+O_h(\log n)$.
Substitution of \eqref{eq:alt} yields the stated logarithmic expansion.
The same comparison gives $(g_h(n)/g(n))^{1/n}\to 1$, and
\eqref{eq:main} then gives the factorially normalized limit.
\end{proof}

\subsection{Sketch of the proof of the main asymptotic}

The asymptotic \eqref{eq:main} is established using methods of Analytic Combinatorics to analyze Nicolaescu's generating function while using computer-assisted techniques to prove supporting lemmas concerning the structure of the function $H$ defined in \eqref{eq:H}.
Let us outline the main ideas in the proof.
Since the generating function $\xi(t)$ for our sequence of interest is described as a compositional inverse, our first step is to apply the Lagrange inversion formula, which expresses the coefficients of the generating function $\xi(t)$ in terms of the coefficient of a large power involving its compositional inverse, namely, the coefficient of $s^{2n}$ in $(s/\theta(s))^{2n+1}$,  or, using \eqref{eq:H}, the coefficient of $r^n$ in $H(r)^{2n+1}$.
Using Cauchy's coefficient formula, we then express this as a contour integral.  Namely, the number of Morse functions $g(n)$ is given by
\be\label{eq:CauchyIntro}
g(n) = \frac{(2n)!}{2\pi i} \oint_{C_\e} \frac{H(z)^{2n+1}}{z^{n+1}} dz,
\ee
where $C_\e$ is a sufficiently small positively oriented
circle centered at the origin.
Hence, the problem reduces to one of asymptotic analysis of integrals.
The saddle-point method (which is essentially Laplace's method applied along an appropriately deformed contour of integration) is often useful for analyzing integrals involving large powers.  A schema adapted to contour integrals of large powers arising in the combinatorial setting is provided in \cite{Flajolet}.  However, $H$ fails to satisfy the criteria for admissibility since $[z^2]H(z)=-23/360<0$.  Turning to ad hoc methods, we verify directly that $H$ possesses the relevant structural properties necessary for applying the saddle-point method.  This consists of deforming the contour of integration and replacing it with a contour that passes through a saddle-point of the phase of the integrand.
Once additional structural properties are verified, the main
contribution to the integral comes from a central arc, where
the integral admits a Gaussian approximation, while the tail
contributions are asymptotically negligible.
In typical applications of the saddle-point method in Analytic Combinatorics, the new contour is simply a circle of larger radius.  However, the presence of a branch cut requires us to choose a modified contour.  

The computational part of the proof requires rigorous bounds
for the elliptic integral defining $H$ and its derivatives
with respect to real and complex parameters. We obtain these bounds using complex
interval arithmetic together with Birkhoff--Young quadrature and
explicit remainder estimates, accounting for both rounding and
quadrature errors. Newton's method supplies an approximate saddle
point, which is then validated using the Newton--Kantorovich theorem.
The interval enclosures provide both local and global estimates:
they establish nondegeneracy and monotonicity near the saddle, while also 
bounding the modulus of the exponential factor over the remainder of the contour.

The MATLAB codes implementing the computer-assisted proofs,
the computational certificate, and instructions for reproducing
the results are available on the project webpage:
\begin{center}
\url{https://j-mireles-james.github.io/Arnold-Conjecture-Morse-Enumeration/}
\end{center}
Let us also mention that another approach to the validated computations discussed in 
this paper, based on the use of validated analytic Taylor models, was developed 
in the Ph.D. dissertation of the first author.  We direct the interested reader 
to \cite{Dhakal2023}.

This rigorous computational framework is robust and extends to handle other parameter-dependent hyperelliptic
integrals, provided that the integration paths avoid branch points
and a consistent analytic branch is specified, offering a general
tool for asymptotic analysis of generating functions defined through
such integrals.

\section{Proof of Theorems \ref{thm:main}, \ref{thm:bound}, and \ref{thm:genus-sandwich}}\label{sec:main}

We begin with the proof of the sandwich estimate (Theorem \ref{thm:genus-sandwich}) which requires only elementary combinatorics. 

\subsection{Proof of the sandwich estimate}
\label{sec:genus-sandwich-proof}

\begin{proof}[Proof of Theorem~\ref{thm:genus-sandwich}]
The case $h=0$ is immediate, so assume $h\geq 1$.

For the lower bound, start with a Morse tree having $n-2h$ saddles.
On the unique edge incident to its global minimum, insert $h$ successive
pairs of vertices $(p_1,q_1),\ldots,(p_h,q_h)$. Join each $p_i$ to
$q_i$ by two parallel edges and successive pairs by single edges.
Place the new vertices immediately after the global minimum in the order
$p_1<q_1<\cdots<p_h<q_h$, preserving the order of the original
vertices. Each pair adds two saddles and one independent cycle. The
result is a Morse graph of genus $h$ with $n$ saddles. The construction
is injective: the inserted vertices have ranks $2,\ldots,2h+1$, so
replacing the entire chain by a single edge recovers the original tree.

For the upper bound, let $\Gamma$ be a Morse graph of genus $h\geq 1$
with $n$ saddles. Choose any edge $u\to v$ on a cycle and replace it
by two edges $u\to M$ and $m\to v$, where $m$ and $M$ are new leaves.
Give $m$ the smallest label and $M$ the largest, preserving the relative
order of the original vertices. Since the chosen edge lies on a cycle,
its removal leaves the graph connected and lowers its cycle rank by one.
Attaching the two leaves does not change the cycle rank, and each
original vertex retains its numbers of incoming and outgoing edges.
The result is therefore a Morse graph of genus $h-1$ with $n$ saddles.

Every graph obtained in this way determines its predecessor: remove
its lowest and highest vertices and join the neighbor of the highest
to the neighbor of the lowest, in that direction. Thus distinct input
graphs cannot give the same output, regardless of which cycle edge is
chosen. It follows that $g_h(n)\leq g_{h-1}(n)$, and iteration gives
$g_h(n)\leq g_0(n)=g(n)$.
\end{proof}

\subsection{Proof of the main asymptotic}

We prove Theorem~\ref{thm:main} using three lemmas whose proofs we defer
to Section~\ref{sec:lemmaproofs}.

The proof of Theorem \ref{thm:main} will use the saddle point method.
For more details on this method, we refer the reader to the
authoritative Analytic Combinatorics text by Flajolet and Sedgewick
\cite[Ch. VIII]{Flajolet}.
The case at hand falls into the ``large powers'' paradigm
\cite[Sec. VIII.8]{Flajolet}. However, the generating function
does not satisfy the hypotheses of the ``ready-made'' theorems
in \cite{Flajolet}, and we will require a custom-made adaptation
of the method.

\begin{proof}[Proof of Theorem \ref{thm:main}]
First we express $g(n)/(2n+1)!$ using the Lagrange inversion
formula \cite[Sec. 5.4]{Stanley2} which recovers the coefficients
of a power series from its compositional inverse (cf. \cite{Nico2}).
Applying this with the information provided in
Theorem \ref{thm:Liviu}, we obtain
\begin{equation}\label{eq:Lagrange}
\frac{g(n)}{(2n+1)!}
=[t^{2n+1}]\xi(t)
=\frac{1}{2n+1}[s^{2n}]
\left(\frac{s}{\theta(s)}\right)^{2n+1},
\end{equation}
where we use the coefficient extraction notation
$[t^{2n+1}]\xi(t)$ denoting the coefficient of $t^{2n+1}$
in the power series \eqref{eq:xi} for $\xi(t)$.

With $H(r)$ defined as in \eqref{eq:H}
we have $H(s^2)=s/\theta(s)$ which implies
\[
[r^n](H(r))^{2n+1}
=[s^{2n}]\left(\frac{s}{\theta(s)}\right)^{2n+1}.
\]

Together with \eqref{eq:Lagrange} this gives
\begin{equation}\label{eq:g(n)/(2n)!}
\frac{g(n)}{(2n)!}=[r^n]H(r)^{2n+1}.
\end{equation}

We use Cauchy's formula \cite[Ch. 4, Sec. 2.3]{Ahlfors}
to express this coefficient as an integral
\begin{equation}\label{eq:Cauchy}
[r^n]H(r)^{2n+1}
=\frac{1}{2\pi i}\oint_{C_\e}
\frac{H(z)^{2n+1}}{z^{n+1}}\,dz,
\end{equation}
where the contour of integration $C_\e$ is a small positively-oriented
circle surrounding the origin, which we will deform to a carefully
chosen contour below.

The integral \eqref{eq:Cauchy} is amenable to saddle point
asymptotic analysis and fits into the ``large powers'' paradigm
of \cite[Thm. VIII.8]{Flajolet}.
However, the assumption ${\bf L_1}$
on the non-negativity of coefficients is not satisfied
(indeed, $[z^2]H(z)=-23/360<0$).
For this reason, we will need the following lemmas.

In the logarithms appearing below, we use the principal branch, which is real on the positive real axis.

\begin{lemma}\label{lemma:saddlepoint}
There exists a locally unique positive real number
\[
  r_0\in[16.3363608592983,\,16.3363608593050],
\]
which is a nondegenerate critical point of the function
\[
\Phi(z)=\log\left(\frac{H(z)^2}{z}\right).
\]
More precisely, $\Phi'(r_0)=0$, and its second derivative
satisfies
\[
 \omega:=\Phi''(r_0)\in[0.0005210158520362,\,0.0005210158520733].
 \]
In particular, $\omega>0$.
\end{lemma}

\begin{lemma}\label{lemma:deform}
The function $H$ admits a single-valued analytic
continuation to the slit plane
\[
\Omega
=
\mathbb C\setminus(-\infty,-32/27].
\]
Let $r_0>0$ be the saddle point established in
Lemma~\ref{lemma:saddlepoint}, and define
\[
\Gamma
=
\left\{
z\in\mathbb C:
|z|=r_0,\ \Re z\geq -1
\right\}
\cup
\left\{
z\in\mathbb C:
\Re z=-1,\ |z|\leq r_0
\right\},
\]
oriented counterclockwise.
Then $\Gamma$ is contained in $\Omega$, and the
contour in Cauchy's integral formula
\eqref{eq:Cauchy} may be deformed to $\Gamma$.
In particular,
\[
[r^n]H(r)^{2n+1}
=
\frac{1}{2\pi i}
\int_\Gamma
\frac{H(z)^{2n+1}}{z^{n+1}}\,dz.
\]
\end{lemma}

\begin{lemma}\label{lemma:main}
Let $r_0>0$ be the saddle point established in
Lemma~\ref{lemma:saddlepoint}, and let $\Gamma$
denote the contour defined in
Lemma~\ref{lemma:deform}.

Then
\[
\left|\frac{H(z)^2}{z}\right|
<
\frac{H(r_0)^2}{r_0},
\qquad
z\in\Gamma\setminus\{r_0\}.
\]
In particular, the function
\[
z\longmapsto\left|\frac{H(z)^2}{z}\right|
\]
attains its unique global maximum on $\Gamma$
at $z=r_0$.

Moreover, setting $\alpha=0.2$, the function
\[
\theta\longmapsto |H(r_0e^{i\theta})|
\]
is strictly increasing on $[-\alpha,0]$
and strictly decreasing on $[0,\alpha]$.
\end{lemma}

We defer the proofs of these lemmas until
Section \ref{sec:lemmaproofs}. For now, we focus on showing
how the lemmas are used to finish the proof of the theorem.

As noted above, Cauchy's coefficient formula
\eqref{eq:Cauchy} and the contour deformation in
Lemma~\ref{lemma:deform} give
\begin{equation}\label{eq:Cauchy-deformed}
[r^n]H(r)^{2n+1}
=\frac{1}{2\pi i}\oint_\Gamma
\frac{H(z)^{2n+1}}{z^{n+1}}\,dz,
\end{equation}
where $\Gamma$ is positively oriented.
We may decompose $\Gamma$ into
$\Gamma\cap\{z:|\arg z|<\alpha\}$ and
$\Gamma\setminus\{z:|\arg z|<\alpha\}$,
where $\alpha$ is as in Lemma~\ref{lemma:main}.
We decrease $\alpha$ if necessary so that the first portion
lies on the circular arc.
Let us first consider
\[
\frac{1}{2\pi i}
\int_{\Gamma\cap\{z:|\arg z|<\alpha\}}
\frac{H(z)^{2n+1}}{z^{n+1}}\,dz.
\]
For $x\in[0,\alpha]$, define
\[
J(x):=\frac{1}{2\pi}\int_{-x}^{x}
\frac{H(r_0e^{i\theta})^{2n+1}}{r_0^n}
e^{-in\theta}\,d\theta,
\]
and set $\beta:=\alpha n^{-2/5}$ so that
\begin{align*}
\frac{1}{2\pi i}
\int_{\Gamma\cap\{z:|\arg z|<\alpha\}}
\frac{H(z)^{2n+1}}{z^{n+1}}\,dz
&=\frac{1}{2\pi i}\int_{-\alpha}^{\alpha}
\frac{H(r_0e^{i\theta})^{2n+1}}
{(r_0e^{i\theta})^{n+1}}
ir_0e^{i\theta}\,d\theta\\
&=J(\alpha)
=J(\alpha)-J(\beta)+J(\beta).
\end{align*}

Define
\[
f(z):=2\log H(z)-\log z
\]
near $r_0$, so that $e^{f(z)}=H(z)^2/z$.
By Lemma~\ref{lemma:saddlepoint},
$f'(r_0)=0$ and $f''(r_0)=\omega>0$.
Analyticity near $r_0$ gives
\begin{equation}\label{eq:phase-expansion}
f(r_0e^{i\theta})
=f(r_0)-\frac{\omega r_0^2}{2}\theta^2
+b_3\theta^3+O(\theta^4),
\qquad \theta\to0,
\end{equation}
for a constant $b_3\in\mathbb C$. Likewise,
\[
\frac{H(r_0e^{i\theta})}{H(r_0)}
=1+a_1\theta+O(\theta^2)
\]
for a constant $a_1\in\mathbb C$.

Since $\beta=\alpha n^{-2/5}$, we have
$n\beta^3=O(n^{-1/5})$.
Expanding the exponential in \eqref{eq:phase-expansion}
therefore gives, uniformly for $|\theta|\leq\beta$,
\[
\exp\bigl(n b_3\theta^3+nO(\theta^4)\bigr)
=1+n b_3\theta^3
+O\bigl(n\theta^4+n^2\theta^6\bigr).
\]
Multiplying by the amplitude expansion, we obtain
\begin{equation}\label{eq:J-Gaussian}
\begin{aligned}
J(\beta)
&=\frac{1}{2\pi}\int_{-\beta}^{\beta}
H(r_0e^{i\theta})e^{nf(r_0e^{i\theta})}\,d\theta\\
&=\frac{H(r_0)^{2n+1}}{2\pi r_0^n}
\int_{-\beta}^{\beta}
e^{-n\omega r_0^2\theta^2/2}
\Bigl(
1+a_1\theta+n b_3\theta^3
+O\bigl(\theta^2+n\theta^4+n^2\theta^6\bigr)
\Bigr)\,d\theta.
\end{aligned}
\end{equation}
The error estimate is uniform on the integration interval.
The terms $a_1\theta$ and $n b_3\theta^3$ are odd,
so their integrals in \eqref{eq:J-Gaussian} vanish.
Moreover, the Gaussian moment estimates
\[
\int_{-\beta}^{\beta}
|\theta|^{2k}e^{-n\omega r_0^2\theta^2/2}\,d\theta
=O\bigl(n^{-k-1/2}\bigr),
\qquad k=1,2,3,
\]
show that the integrated remainder inside the prefactor in
\eqref{eq:J-Gaussian} is $O(n^{-3/2})$.

Making the change of variables $u=r_0\sqrt n\,\theta$ and applying these error estimates
gives
\begin{equation}\label{eq:J-rescaled}
J(\beta)
=\frac{H(r_0)^{2n+1}}{2\pi r_0^{n+1}\sqrt n}
\left(
\int_{-\alpha r_0 n^{1/10}}^{\alpha r_0 n^{1/10}}
e^{-\omega u^2/2}\,du
+O(n^{-1})
\right).
\end{equation}
Since $\omega>0$, the Gaussian tails satisfy
\[
\int_{|u|>\alpha r_0 n^{1/10}}
e^{-\omega u^2/2}\,du
=O\bigl(e^{-c n^{1/5}}\bigr)
\]
for some constant $c>0$.
Applying this estimate and the Gaussian integral formula
in \eqref{eq:J-rescaled}, we obtain
\begin{equation}\label{eq:J-asymptotic}
J(\beta)
=\frac{H(r_0)^{2n+1}}
{r_0^{n+1}\sqrt{2\pi n\omega}}
\bigl(1+O(n^{-1})\bigr).
\end{equation}

Next, the monotonicity in Lemma~\ref{lemma:main} gives
\begin{equation}\label{eq:intermediate-bound}
\begin{aligned}
|J(\alpha)-J(\beta)|
&\leq\frac{1}{2\pi r_0^n}
\left(
\int_{-\alpha}^{-\beta}
|H(r_0e^{i\theta})|^{2n+1}\,d\theta
+
\int_{\beta}^{\alpha}
|H(r_0e^{i\theta})|^{2n+1}\,d\theta
\right)\\
&\leq\frac{\alpha-\beta}{2\pi r_0^n}
\left(
|H(r_0e^{-i\beta})|^{2n+1}
+
|H(r_0e^{i\beta})|^{2n+1}
\right).
\end{aligned}
\end{equation}
Evaluating \eqref{eq:phase-expansion} at
$\theta=\pm\beta$ yields
\begin{equation}\label{eq:cutoff-decay}
\frac{|H(r_0e^{\pm i\beta})|^{2n+1}}{r_0^n}
=
H(r_0)e^{nf(r_0)}
e^{-\omega r_0^2\alpha^2 n^{1/5}/2}
\bigl(1+O(n^{-1/5})\bigr).
\end{equation}

Combining \eqref{eq:intermediate-bound} with
\eqref{eq:cutoff-decay}, and using
$e^{nf(r_0)}=H(r_0)^{2n}/r_0^n$, we obtain
\begin{equation}\label{eq:intermediate-negligible}
|J(\alpha)-J(\beta)|
=o\left(
\frac{H(r_0)^{2n+1}}{r_0^{n+1}n^{3/2}}
\right),
\end{equation}
since $e^{-\omega r_0^2\alpha^2 n^{1/5}/2}
=o(n^{-3/2})$.
This contribution is of smaller order than the error term appearing in \eqref{eq:J-asymptotic}.

It remains to estimate the integral over the rest of
$\Gamma$. Let
\[
\Gamma_{\mathrm{far}}
:=\{z\in\Gamma:|\arg z|\geq\alpha\},
\qquad
m_k:=\max_{z\in\Gamma_{\mathrm{far}}}
\left|\frac{H(z)^k}{z}\right|,
\quad k=1,2.
\]
Then
\begin{equation}\label{eq:far-bound}
\begin{aligned}
\left|
\frac{1}{2\pi i}\int_{\Gamma_{\mathrm{far}}}
\frac{H(z)^{2n+1}}{z^{n+1}}\,dz
\right|
&\leq\frac{1}{2\pi}\int_{\Gamma_{\mathrm{far}}}
\left|\frac{H(z)}{z}\right|
\left|\frac{H(z)^2}{z}\right|^n\,|dz|\\
&\leq
\frac{\operatorname{Length}(\Gamma_{\mathrm{far}})}
{2\pi}\,m_1m_2^n.
\end{aligned}
\end{equation}
By Lemma~\ref{lemma:main} and compactness of
$\Gamma_{\mathrm{far}}$,
$m_2<H(r_0)^2/r_0=\rho$.

Since $\Gamma_{\mathrm{far}}$, $m_1$, and $m_2$
are independent of $n$, and
$(m_2/\rho)^n=o(n^{-3/2})$,
\eqref{eq:far-bound} implies
\begin{equation}\label{eq:far-negligible}
\left|
\frac{1}{2\pi i}\int_{\Gamma_{\mathrm{far}}}
\frac{H(z)^{2n+1}}{z^{n+1}}\,dz
\right|
=o\left(
\frac{H(r_0)^{2n+1}}{r_0^{n+1}n^{3/2}}
\right).
\end{equation}

Finally, the contour decomposition gives
\[
\frac{1}{2\pi i}\oint_\Gamma
\frac{H(z)^{2n+1}}{z^{n+1}}\,dz
=
J(\beta)+\bigl(J(\alpha)-J(\beta)\bigr)
+\frac{1}{2\pi i}\int_{\Gamma_{\mathrm{far}}}
\frac{H(z)^{2n+1}}{z^{n+1}}\,dz.
\]
Substituting \eqref{eq:J-asymptotic},
\eqref{eq:intermediate-negligible}, and
\eqref{eq:far-negligible} into this identity, and using
\eqref{eq:Cauchy-deformed}, we conclude that
\begin{equation}\label{eq:asymp}
[r^n]H(r)^{2n+1}
=
\frac{H(r_0)^{2n+1}}
{r_0^{n+1}\sqrt{2\pi n\omega}}
\bigl(1+O(n^{-1})\bigr),
\qquad n\to\infty.
\end{equation}
Combining \eqref{eq:asymp} with
\eqref{eq:g(n)/(2n)!} gives
\begin{equation}\label{eq:g-before-factorial}
g(n)
=(2n)!\,\rho^n
\frac{H(r_0)}{r_0\sqrt{2\pi n\omega}}
\bigl(1+O(n^{-1})\bigr).
\end{equation}
Using $(2n)!=(2n+1)!/(2n+1)$ and
\[
\frac{1}{(2n+1)\sqrt n}
=\frac{1}{2n^{3/2}}\bigl(1+O(n^{-1})\bigr)
\]
in \eqref{eq:g-before-factorial}, we obtain
\begin{equation}\label{eq:g-final-asymptotic}
\begin{aligned}
g(n)
&=(2n+1)!\,\rho^n
\frac{H(r_0)}{r_0\sqrt{2\pi\omega}}\,
\frac{1+O(n^{-1})}{(2n+1)\sqrt n}\\
&=(2n+1)!\,\rho^n\frac{C}{n^{3/2}}
\bigl(1+O(n^{-1})\bigr),
\end{aligned}
\end{equation}
where $C=H(r_0)/(2r_0\sqrt{2\pi\omega})$.
This proves Theorem~\ref{thm:main}.
\end{proof}


\subsection{Proof of the non-asymptotic bound}

\begin{proof}[Proof of Theorem \ref{thm:bound}]
By \eqref{eq:g(n)/(2n)!} and
\eqref{eq:Cauchy-deformed},
\[
\frac{g(n)}{(2n+1)!}
=\frac{1}{2\pi i(2n+1)}
\oint_\Gamma
\frac{H(z)}{z}
\left(\frac{H(z)^2}{z}\right)^n\,dz.
\]
Lemma~\ref{lemma:main} gives
\[
\left|\frac{H(z)^2}{z}\right|\leq\rho
\qquad (z\in\Gamma).
\]
Moreover, $|z|\geq1$ on $\Gamma$, since $r_0>1$.
Consequently,
\[
\left|\frac{H(z)}{z}\right|^2
=\frac{1}{|z|}
\left|\frac{H(z)^2}{z}\right|
\leq\rho.
\]
The contour $\Gamma$ is obtained from the circle
$|z|=r_0$ by replacing its leftmost arc with a chord,
so $\operatorname{Length}(\Gamma)\leq2\pi r_0$.
Taking absolute values in the integral therefore yields
\[
\frac{g(n)}{(2n+1)!}
\leq
\frac{\operatorname{Length}(\Gamma)}{2\pi(2n+1)}
\sqrt{\rho}\,\rho^n
\leq
\frac{r_0\sqrt{\rho}}{2n+1}\rho^n.
\]
\end{proof}

\section{Validated computations} \label{sec:validated}

A rigorous evaluation of the integrals in Section~\ref{sec:main} must account
for both rounding and truncation errors. We use outward-rounded interval
arithmetic for the former and explicit quadrature remainder estimates for
the latter.

\subsection{Interval arithmetic}
\label{sec:Intervals}

The basic idea of interval arithmetic is to replace an individual
real number (typically represented on a modern digital 
computer using floating-point arithmetic)
 by a closed interval, guaranteed to
contain it. So, rather than representing 
a real number $x$ by a floating-point
approximation $\bar x$, we represent it by an interval
$X=[\underline{x},\overline{x}]$ satisfying
$x\in X$. Arithmetic operations are then extended from
real numbers to intervals in such a way that the resulting
interval contains every possible result of the corresponding
operation on elements of the input intervals.
Interval arithmetic is especially valuable for problems
which require us to check a finite number of inequalities.

For example, if $X=[a,b]$ and $Y=[c,d]$, then
\[
X+Y=[a+c,b+d],
\]
while multiplication is defined by
\[
XY=
\bigl[
\min\{ac,ad,bc,bd\},
\max\{ac,ad,bc,bd\}
\bigr].
\]
Similarly, division is defined whenever the denominator
interval does not contain zero. More generally, elementary
functions such as the exponential, logarithm, and square
root can be extended to interval arguments, provided
the relevant domain restrictions are satisfied.
The fundamental property is that an interval evaluation
of an arithmetic expression encloses its value for every
choice of inputs from the specified intervals.

Of course, the endpoints of the intervals must themselves
be represented on a computer, where floating-point arithmetic
introduces rounding errors. The key additional ingredient
is therefore \emph{outward rounding}: whenever an interval
endpoint is computed, the lower endpoint is rounded toward
negative infinity and the upper endpoint toward positive
infinity.  

The outward rounding produces so-called "wrapping effects."
For example repeated or near repeated 
occurrences of the same variable
are generally treated independently, so the interval
evaluation of $X-X$ need not be the singleton $\{0\}$.
This overestimation affects the sharpness of the bounds,
but not their validity. One standard remedy is to subdivide
the domain into smaller intervals, evaluate the function
on each subinterval, and combine the resulting enclosures.
This principle plays an important role in the adaptive
validated integration algorithm developed below.

The mathematical foundation for interval arithmetic
is provided by the IEEE 754 floating-point standard, which
specifies correctly rounded results for the basic arithmetic
operations under prescribed rounding modes. In particular,
rounding toward negative infinity produces a floating-point
number no greater than the exact result, while rounding
toward positive infinity produces one no smaller than the
exact result. Thus, floating-point rounding errors are
automatically absorbed into the resulting interval.
Consequently, interval computations produce
mathematically rigorous bounds, even though the underlying
arithmetic is performed with finite-precision floating-point
numbers and subject to rounding errors. 

For an accessible introduction to IEEE floating-point
arithmetic and its rounding guarantees, see Overton
\cite{Overton2025}. For detailed discussions of interval
arithmetic and its implementation in the IntLab library, see Rump
\cite{Ru99a,MR2652784}.
The reader interested in a more general introduction to 
interval analysis, and many additional applications 
to mathematically rigorous numerical analysis, is referred to 
the books of \cite{Moore1966,MooreKearfottCloud2009,Tucker2011}.

The same principles extend naturally to complex arithmetic.
A complex interval, represented here as a \emph{complex ball},
is a set of the form
\[
B(c,r):=\{z\in\mathbb{C}:|z-c|\leq r\},
\]
where the center $c\in\mathbb{C}$ and radius $r\geq 0$
are represented using floating-point numbers.
Arithmetic operations are extended to complex balls
so that the resulting ball contains every possible value
of the corresponding operation on its operands.

For example, given $A=B(a,r)$ and $B=B(b,s)$, we have
\begin{align*}
A+B &\subseteq B(a+b,r+s),\\
AB &\subseteq B(ab,|a|s+|b|r+rs),\\
A/B &\subseteq
B\left(\frac{a}{b},
\frac{|b|r+|a|s}{|b|(|b|-s)}\right),
\end{align*}
where division requires $|b|>s$, so that $0\notin B$.
In practice, these complex operations are implemented
using real interval arithmetic applied to the real and
imaginary parts of the centers, together with the radii.
For example, complex multiplication is reduced to real
additions and multiplications, while bounds on the
resulting radii are computed using real interval operations.
The displayed formulas describe exact mathematical
inclusions; their floating-point implementations must
additionally account for rounding errors in the computed
centers and radii. This is accomplished using outward
rounding, ensuring that the resulting complex balls
rigorously enclose the exact results.

An important consideration when working with complex
intervals is the choice of branches for multivalued
analytic functions. For example, the principal branch
of the complex square root is defined by
\[
\sqrt{z}
=\exp\left(\frac{1}{2}\operatorname{Log}z\right),
\]
where $\operatorname{Log}$ denotes the principal logarithm,
with branch cut along the nonpositive real axis.
On any disk avoiding this branch cut, the principal
square root is analytic, and a validated complex interval
evaluation provides an enclosure of its image.
More generally, the same considerations apply to
fractional powers $z^\alpha$, which may be defined
in terms of the complex logarithm.

A subtlety arises when a complex interval intersects
a branch cut. In this case, the principal branch is
not analytic throughout the interval, even though
another consistent analytic branch may exist on the
domain under consideration. Consequently, interval
evaluations involving fractional powers must be
accompanied by appropriate checks of the analyticity
and branch conditions required by the mathematical
argument. In the present work, the integrands contain
fractional powers of
\[
Q(x,z)=1+(2x-x^2)z+\frac{x^4z^2}{4}.
\]
Our validated integration arguments therefore require
that the relevant complex neighborhoods of the
integration path admit a consistent analytic branch
of $Q(x,z)^{-1/2}$. In particular, we will verify
a sufficient condition ensuring that the principal
branch is analytic on every complex disk used in
the quadrature estimates. For further discussion
of complex interval functions and branch-related
issues, see \cite{Ru99a,MR2652784}.

All interval computations in the present work are
performed using INTLAB, the MATLAB package developed
by Rump \cite{Ru99a}. INTLAB implements real and
complex interval arithmetic, including basic arithmetic
operations and validated enclosures for elementary
functions such as exponentials, logarithms, and square
roots. These tools allow us to combine explicit analytic
error estimates with rigorous numerical computations.
In particular, we use interval arithmetic to evaluate
the integrals defining our analytic functions and their
derivatives, to validate solutions of nonlinear equations,
and to establish strict inequalities along the contours
appearing in the saddle-point analysis.
The computations reported in Section~\ref{sec:lemmaproofs} were performed with INTLAB~13
in MATLAB R2023b Update~2 on Apple silicon (\texttt{MACA64}).
The full validation took approximately 14 seconds.
The accompanying MATLAB supplement contains the driver
\texttt{run\_MorsePaperCertificate.m}, its two auxiliary routines,
and the complete validation transcript.

\subsubsection{A Newton--Kantorovich theorem}

We conclude this section by recalling a version of the
Newton--Kantorovich theorem for analytic functions of one
complex variable. The following result is taken from
\cite[Theorem 2.2]{LessardMirelesJames2020}, though
similar results, as well as far-reaching generalizations,
 are found in the references.  While the following contains 
 exactly what we need for the present work, we claim no novelty 
 in this result.  

\begin{thm}[Newton--Kantorovich]
\label{thm:newton_kantorovich}
Let $\bar z\in\mathbb C$, $r_*>0$, and suppose that
$g:B_{r_*}(\bar z)\to\mathbb C$ is analytic, with
$g'(\bar z)\neq 0$. Define
\[
    a=\frac{1}{g'(\bar z)}.
\]
Suppose that $Y,Z>0$ satisfy
\begin{equation}\label{eq:NK_Y}
    |ag(\bar z)|\leq Y,
\end{equation}
and
\begin{equation}\label{eq:NK_Z}
    |a|\sup_{z\in B_{r_*}(\bar z)}
    |g''(z)|\leq Z.
\end{equation}
Define the radii polynomial
\[
    p(r)=Zr^2-r+Y.
\]
If there exists $0<r<r_*$ such that
\[
    p(r)<0,
\]
then there exists a unique $z_*\in B_r(\bar z)$
satisfying
\[
    g(z_*)=0.
\]
Moreover, the zero is simple, i.e.,
$g'(z_*)\neq 0$.
\end{thm}

The hypotheses of Theorem~\ref{thm:newton_kantorovich}
are particularly well suited to verification using complex
interval arithmetic. Indeed, suppose that $\bar z$ is an
accurate numerical approximation of a zero of $g$.
Using interval arithmetic, we compute enclosures
$\boldsymbol{g}_0$ and $\boldsymbol{g}_1$ of
$g(\bar z)$ and $g'(\bar z)$, respectively.
If $0\notin\boldsymbol{g}_1$, then interval division
provides an enclosure
\[
\boldsymbol{a}=\frac{1}{\boldsymbol{g}_1}
\]
of the exact inverse derivative
$a=1/g'(\bar z)$. We also compute a complex interval
$\boldsymbol{g}_2$ enclosing the range of $g''$
throughout the disk $B_{r_*}(\bar z)$.
The required constants $Y$ and $Z$ can then be
obtained by taking rigorous upper bounds
\[
Y\geq\sup|\boldsymbol{a}\boldsymbol{g}_0|,
\qquad
Z\geq\sup|\boldsymbol{a}\boldsymbol{g}_2|.
\]
Here the supremum of the modulus of a complex interval
denotes the largest modulus of any point in the
corresponding enclosure. Since every operation is
performed using outward rounding, these bounds
rigorously account for both the uncertainty in the
computed quantities and the errors introduced by
floating-point arithmetic.

Thus, interval arithmetic provides exactly the
information needed to apply the Newton--Kantorovich
theorem. Once $Y$ and $Z$ have been obtained,
the existence and local uniqueness of a zero reduce
to verifying the explicit inequality $p(r)<0$
for some $0<r<r_*$. In our application, the function
$g$ is the saddle-point function $K$, whose values
and first two derivatives are defined by integrals.

\subsection{Birkhoff-Young quadrature and interval enclosure of integrals} \label{sec:BYquadrature}

The analytic functions studied in this paper are defined in terms of definite integrals 
of certain analytic integrands.  To validate enclosures of 
functions and derivative evaluations,
 it is then essential to approximate integrals via finite sums equipped with 
computable, mathematically rigorous error bounds.  
We exploit the following classical quadrature formula and associated
error estimate for analytic functions. The result was established by
Birkhoff and Young in the 1950s \cite{MR38728,MR46749}.
We refer the interested reader to \cite{MR3628090} for more 
recent developments and additional references.

Let $r>0$, $c\in\mathbb C$, and suppose that
$f$ is analytic on a neighborhood of
the closed disk
\[
    B_r(c)=\{w\in\mathbb C:|w-c|\leq r\}.
\]
For $0<h<r$, define the Birkhoff--Young approximation
\begin{equation}\label{eq:BY_approx}
I_h^{\mathrm{BY}}(c,f)
=
\frac{h}{15}\left[
24f(c)+4\bigl(f(c+h)+f(c-h)\bigr)
-\bigl(f(c+ih)+f(c-ih)\bigr)
\right].
\end{equation}
Then
\[
\int_{c-h}^{c+h} f(w)\,dw
=
I_h^{\mathrm{BY}}(c,f)+R_h^{\mathrm{BY}}(c,f),
\]
where the remainder satisfies the explicit estimate
\begin{equation}\label{eq:BY_remainder}
\left|R_h^{\mathrm{BY}}(c,f)\right|
\leq
\frac{h^7}{1890}
\max_{w\in B_r(c)}|f^{(6)}(w)|.
\end{equation}
Here $f^{(6)}$ denotes the sixth complex derivative.
The quadrature formula is exact for polynomials of degree
at most five.

The estimate \eqref{eq:BY_remainder} is well suited
to rigorous numerical integration. Complex interval
arithmetic allows us to enclose the evaluations appearing
in \eqref{eq:BY_approx}, as well as the range of
$f^{(6)}$ on the disk $B_r(c)$. We may therefore
construct an explicit complex ball containing the exact
value of the integral. Applying this construction to a
partition of the integration interval, and summing the
resulting enclosures, yields a rigorous enclosure of
the complete integral.

In our application, the integrands defining $G$, $K$,
and their derivatives involve fractional powers of
the polynomial
\[
Q(x,z)=1+(2x-x^2)z+\frac{x^4z^2}{4}.
\]
The required sixth derivatives with respect to the
integration variable $x$ are computed using a
Taylor-mode automatic differentiation scheme described
in Appendix~\ref{sec:automatic_differentiation}.
The resulting expressions are evaluated using complex
interval arithmetic, providing rigorous bounds on
the remainders in \eqref{eq:BY_remainder}. Since the
integrands involve fractional powers, we must also
verify that the chosen square-root branch is analytic
on the complex disks used in the quadrature. This
condition is incorporated into the adaptive validated
integration algorithm described below.

\subsubsection{Validated evaluation of the elliptic integral $G(z)$}

Consider the function $G$ defined in Equation
\eqref{eq:Gdefn}, and write
\[
G(z)=\int_0^1 f_z(x)\,dx,
\qquad
f_z(x)=\frac{1}{\sqrt{Q(x,z)}},
\]
where
\[
Q(x,z)=1+(2x-x^2)z+\frac{x^4z^2}{4}.
\]
We regard $z\in\mathbb C$ as a fixed parameter and seek
a rigorous complex interval enclosure of $G(z)$.

The Birkhoff--Young formula requires that $f_z$ admit
an analytic continuation to complex neighborhoods of
the integration interval. In particular, $Q(x,z)$ must
be nonzero on these neighborhoods, and the square root
must be taken on a consistent analytic branch.

To illustrate the construction, consider first a uniform
partition of $[0,1]$ into $N$ subintervals, with centers
and half-widths
\[
x_j=\frac{2j-1}{2N},
\qquad
h=\frac{1}{2N},
\qquad 1\leq j\leq N.
\]
Applying the Birkhoff--Young formula on each subinterval
gives
\[
G(z)=\sum_{j=1}^N
\left(
I_h^{\mathrm{BY}}(x_j,f_z)
+
R_h^{\mathrm{BY}}(x_j,f_z)
\right).
\]

Choose $r>h$ such that $f_z$ is analytic on a
neighborhood of each disk $B_r(x_j)$, and define
\[
M_j=\max_{w\in B_r(x_j)}
\left|\frac{\partial^6 f_z}{\partial x^6}(w)\right|.
\]
Then
\[
\left|R_h^{\mathrm{BY}}(x_j,f_z)\right|
\leq \varepsilon_j,
\qquad
\varepsilon_j=\frac{h^7}{1890}M_j.
\]

In practice, interval evaluation of the Taylor recurrence in
Appendix~\ref{sec:automatic_differentiation} supplies an upper bound for $M_j$.

Writing $B_\varepsilon(0)$ for the complex ball centered
at zero with radius $\varepsilon$, we obtain the inclusion
\[
G(z)\in
\sum_{j=1}^N
\left(
\boldsymbol{I}_j+B_{\varepsilon_j}(0)
\right),
\]
where $\boldsymbol{I}_j$ denotes the complex interval
evaluation of $I_h^{\mathrm{BY}}(x_j,f_z)$.
All arithmetic in this expression is performed using
rigorous interval operations.

The same construction applies when $z$ belongs to a
complex parameter ball $Z$, provided a consistent analytic
branch exists for all parameters under consideration.
In that case, the resulting interval encloses the set
$\{G(z):z\in Z\}$.

\subsubsection{Adaptive validated integration}

For computational efficiency, we do not use a uniform
partition of the integration interval $[0,1]$.
Instead, the interval is subdivided adaptively, with
each subinterval required to satisfy a prescribed local
tolerance $\tau>0$ for the rigorous Birkhoff--Young
remainder estimate \eqref{eq:BY_remainder}.

The algorithm proceeds by considering a partition of
$[0,1]$ into candidate integration subintervals.
For each subinterval, we construct a slightly enlarged
complex disk centered at its midpoint and compute a
rigorous enclosure of the sixth derivative of the
integrand on this disk. These derivatives are computed
using Taylor-mode automatic differentiation, as described
in Appendix~\ref{sec:automatic_differentiation}.
This procedure replaces the evaluation of large symbolic
derivative expressions with a short recurrence involving
only algebraic operations. Since the recurrence consists
of exact algebraic identities, its evaluation using INTLAB
provides rigorous derivative enclosures, without introducing
finite-difference or Taylor-truncation errors.

In addition to estimating the quadrature remainder,
we verify that the principal square-root branch appearing
in the integrand is analytic throughout the corresponding
complex disk. If either the analyticity condition cannot
be certified or the remainder bound exceeds the prescribed
tolerance, the proposed subinterval is bisected and tested
again. Once both conditions are satisfied, the validated
Birkhoff--Young quadrature contribution is accumulated.
The procedure continues until the accepted subintervals
form a partition of $[0,1]$.

In our implementation, the derivative enclosure is
evaluated on the disk of radius $1.001h$, where $h$
denotes the half-width of the candidate subinterval.
This provides a small enlargement of the disk containing
the quadrature nodes. Candidate subintervals may be
processed sequentially or in batches, with failed
subintervals refined by bisection. The accepted
subintervals cover $[0,1]$ exactly, with no gaps
or overlaps.

A sequential formulation of the algorithm is summarized
below; the vectorized implementation used in our
computations is described in the subsequent remark.
All evaluations contributing to the quadrature and
its error bounds are performed using INTLAB.
Ordinary floating-point arithmetic is used only
to propose mesh endpoints, which are interpreted
as exact representable real numbers when defining
the integration subintervals. All subsequent
computations involving the interval endpoints,
midpoints, half-widths, quadrature values, and
remainder estimates use interval arithmetic with
outward rounding.

Since $\tau$ is a local tolerance, the total
quadrature remainder is enclosed by a complex
disk whose radius is the sum of the validated
local remainder bounds. Adding this disk to
the interval enclosure of the sum of the
Birkhoff--Young approximations produces a
rigorous enclosure of the complete integral.

\begin{algorithm}[t]
\caption{Adaptive validated Birkhoff--Young integration}
\label{alg:validated_BY}
\begin{algorithmic}[1]

\Require Integrand $f(x,z)$, sixth derivative
$f^{(6)}(x,z)$, polynomial $Q(x,z)$,
parameter interval $Z$, local tolerance $\tau>0$

\Ensure Complex interval $\boldsymbol I$ enclosing
$\displaystyle
\left\{\int_0^1 f(x,z)\,dx:z\in Z\right\}$

\State $\ell\gets 0$
\State $h_{\mathrm{guess}}\gets 0.05$
\State $\boldsymbol I\gets 0$
\State $\mathbb D\gets B_1(0)$
\Comment{Complex unit disk}

\While{$\ell<1$}

    \State $b\gets \min\{1,\ell+2h_{\mathrm{guess}}\}$
    \Comment{Propose right endpoint}

    \Repeat

        \State $h\gets (b-\ell)/2$
        \State $c\gets (\ell+b)/2$

        \State $\boldsymbol D\gets c+1.001h\,\mathbb D$
        \Comment{Enlarged complex disk}

        \State $\boldsymbol W\gets Q(\boldsymbol D,Z)$
        \Comment{Interval evaluation}

        \State $\mathrm{branchOK}\gets
        (\inf\Re\boldsymbol W>0)\vee
        (\inf\Im\boldsymbol W>0)\vee
        (\sup\Im\boldsymbol W<0)$

        \If{$\mathrm{branchOK}$}

            \State $\boldsymbol M\gets
            \left|f^{(6)}(\boldsymbol D,Z)\right|$

            \State $\displaystyle
            \varepsilon\gets
            \sup\left(
            \frac{h^7}{1890}\boldsymbol M
            \right)$

        \Else

            \State $\varepsilon\gets+\infty$
            \Comment{Branch not certified}

        \EndIf

        \If{$\varepsilon\geq\tau$}
            \State $b\gets \ell+(b-\ell)/2$
            \Comment{Bisect proposed panel}
        \EndIf

    \Until{$\varepsilon<\tau$}

    \State $\boldsymbol Q_{\mathrm{BY}}\gets
    I_h^{\mathrm{BY}}(c,f(\cdot,Z))$
    \Comment{Equation \eqref{eq:BY_approx}}

    \State $\boldsymbol I\gets
    \boldsymbol I+\boldsymbol Q_{\mathrm{BY}}
    +B_{\varepsilon}(0)$

    \State $h_{\mathrm{guess}}\gets 1.25h$
    \Comment{Propose a larger next panel}

    \State $\ell\gets b$
    \Comment{Advance to accepted endpoint}

\EndWhile

\State \Return $\boldsymbol I$

\end{algorithmic}
\end{algorithm}

\begin{remark}[Validation of the integral]
For each accepted subinterval $[\ell_j,b_j]$, the
Birkhoff--Young remainder estimate
\eqref{eq:BY_remainder} guarantees that
\[
\int_{\ell_j}^{b_j}f(x,z)\,dx
\in
\boldsymbol I_j^{\mathrm{BY}}
+B_{\varepsilon_j}(0),
\]
where $\boldsymbol I_j^{\mathrm{BY}}$ is the interval
evaluation of the quadrature formula
\eqref{eq:BY_approx}, and $\varepsilon_j$ is the
validated remainder bound. Since the accepted
subintervals form a partition of $[0,1]$, we obtain
\[
\int_0^1 f(x,z)\,dx
\in
\sum_j
\left(
\boldsymbol I_j^{\mathrm{BY}}
+B_{\varepsilon_j}(0)
\right).
\]
All operations are performed using interval arithmetic
with outward rounding, so the resulting enclosure
accounts for both quadrature and floating-point errors.
The argument applies uniformly to all $z$ in a complex
parameter interval $Z$, provided the required
analyticity conditions hold throughout the corresponding
domains.
\end{remark}

\begin{remark}[Validation of the square-root branch]
The integrands appearing in our application involve
fractional powers of the polynomial
\[
Q(x,z)=1+(2x-x^2)z+\frac{x^4z^2}{4}.
\]
The Birkhoff--Young remainder estimate requires these
integrands to be analytic on a complex neighborhood
of each integration subinterval.

For a complex parameter interval $Z$ and an integration
disk $D_j=B_{1.001h_j}(c_j)$, a sufficient condition
for the analyticity of the principal square root is
\begin{equation}
\label{eq:sqrt_branch_condition}
Q(D_j,Z)\cap(-\infty,0]=\varnothing.
\end{equation}

We verify this condition using INTLAB.
Specifically, let $\boldsymbol W_j$ denote a complex
interval enclosure of $Q(D_j,Z)$.
The condition \eqref{eq:sqrt_branch_condition}
is guaranteed whenever
\[
\inf\Re(\boldsymbol W_j)>0,
\quad\text{or}\quad
\inf\Im(\boldsymbol W_j)>0,
\quad\text{or}\quad
\sup\Im(\boldsymbol W_j)<0.
\]
These are precisely the conditions checked in
Algorithm~\ref{alg:validated_BY}. If none can be
verified, the proposed integration subinterval
is rejected and subdivided.

We emphasize that this test is sufficient but not
necessary for analyticity. An analytic square root
may exist even when the image of $Q$ intersects
the branch cut of the principal square root.
Our condition is designed to certify the particular
analytic branch used in the interval evaluations.
\end{remark}

\begin{remark}[Vectorized implementation]
Algorithm~\ref{alg:validated_BY} presents a sequential
formulation of the adaptive Birkhoff--Young quadrature.
For computational efficiency, our MATLAB implementation
uses a vectorized variant in which $[0,1]$ is initially
partitioned into finitely many subintervals.
The analyticity and remainder estimates are evaluated
simultaneously on batches of subintervals, and those
which fail either test are bisected.

The sequential and vectorized implementations use
the same quadrature formula, analytic error estimate,
and interval validation criteria. They differ only
in the selection and processing of the integration
subintervals. Consequently, the mathematical
justification of the resulting integral enclosures
is identical.
\end{remark}

\subsection{Validated evaluation of the functions and their derivatives}
\label{sec:validated_functions}

We now describe how the functions appearing in the
saddle-point analysis, together with their derivatives,
are evaluated using the validated integration algorithm
developed in Section~\ref{sec:BYquadrature}.

Recall from \eqref{eq:H} that
$H(z)=1/G(z)$, where
\begin{equation}\label{eq:Gdefn}
G(z)=\int_0^1 Q(x,z)^{-1/2}\,dx,
\qquad
Q(x,z)=1+(2x-x^2)z+\frac{x^4z^2}{4}.
\end{equation}
On parameter domains where the chosen square-root branch
is analytic, differentiation under the integral sign gives
\[
G^{(j)}(z)=\int_0^1 g_j(x,z)\,dx,
\qquad j=0,1,2,
\]
where
\begin{align*}
g_0(x,z)&=Q(x,z)^{-1/2},\\
g_1(x,z)&=-\frac12 Q_z(x,z)Q(x,z)^{-3/2},\\
g_2(x,z)&=\frac34 Q_z(x,z)^2Q(x,z)^{-5/2}
          -\frac12 Q_{zz}(x,z)Q(x,z)^{-3/2},
\end{align*}
with
\[
Q_z(x,z)=2x-x^2+\frac{x^4z}{2},
\qquad
Q_{zz}(x,z)=\frac{x^4}{2}.
\]

To solve the saddle-point equation \eqref{eq:saddle},
we introduce the function $K$.
In terms of $G$, we have
\begin{equation}\label{eq:K(r)}
K(z)=G(z)+2zG'(z)
    =\int_0^1 k(x,z)\,dx,
\end{equation}
where
\[
k(x,z)=
\frac{1-x^4z^2/4}{Q(x,z)^{3/2}}.
\]
Differentiating under the integral sign again gives
\[
K^{(j)}(z)=\int_0^1
\partial_z^j k(x,z)\,dx,
\qquad j=0,1,2.
\]

Thus, the evaluation of $G,G',G''$ and $K,K',K''$
reduces to the computation of six definite integrals
with explicitly defined analytic integrands.
For each of these integrands, the validated
Birkhoff--Young quadrature requires an enclosure
of its sixth partial derivative with respect to
the integration variable $x$
(again, the see Appendix~\ref{sec:automatic_differentiation}
for the evaluation of derivatives).
The six integrands and their corresponding sixth
$x$-derivatives are implemented in the MATLAB routine
\texttt{defineFunctions\_ArnoldProblem\_vectorized\_intval.m}.
These functions provide the inputs to the validated
integration procedure of Algorithm~\ref{alg:validated_BY}.

The validated quadrature contributions and their
remainder enclosures are then summed using complex
interval arithmetic. Consequently, Algorithm~
\ref{alg:validated_BY} returns a complex interval
$\boldsymbol I_f(Z)$ satisfying
\[
\left\{
\int_0^1 f(x,z)\,dx : z\in Z
\right\}
\subseteq \boldsymbol I_f(Z).
\]
Applying this procedure to each of the six integrands
provides rigorous enclosures of
$G(Z)$, $G'(Z)$,  $G''(Z)$, $K(Z)$, $K'(Z)$, and $K''(Z)$.
These enclosures are uniform over the entire
parameter interval $Z$, rather than estimates at
individual sample points.

Once an interval enclosure of $G(Z)$ has been obtained
and verified to exclude zero, interval division provides
a rigorous enclosure of $H(Z)=1/G(Z)$. Similarly,
on parameter domains which also exclude $z=0$, the
function
\[
F(z)=\frac{H(z)^2}{z}
    =\frac{1}{zG(z)^2}
\]
is enclosed using the basic operations of complex
interval arithmetic.

For the Newton--Kantorovich validation of the
saddle point, we use the identity
\[
\frac{d}{dz}
\bigl(2\log H(z)-\log z\bigr)
=-\frac{K(z)}{zG(z)}.
\]
Consequently, at a zero $r_0$ of $K$,
\[
\left.
\frac{d^2}{dz^2}
\bigl(2\log H(z)-\log z\bigr)
\right|_{z=r_0}
=-\frac{K'(r_0)}{r_0G(r_0)}.
\]
The validated enclosures of $K,K'$, and $K''$
provide the bounds required by
Theorem~\ref{thm:newton_kantorovich}, allowing us
to establish the existence, local uniqueness, and
nondegeneracy of the saddle point.

Finally, the validated enclosures of $G,G'$, and $G''$
are used in the angular second-derivative test
\eqref{eq:second_theta_G}, which establishes local
monotonicity of $|H|$ along the circular portion
of the integration contour. Additional evaluations
of $G$ over complex parameter intervals provide
rigorous bounds on $|F|$ along the remainder of
the contour. Together, these computations supply
the structural estimates required for the
saddle-point analysis.


\section{Computer-assisted proofs of the supporting lemmas}\label{sec:lemmaproofs}

\subsection{Proof of Lemma~\ref{lemma:saddlepoint} (the saddle point)}
\label{firstlemmavalidation}

\begin{proof}
With $K=G+2zG'$ as in \eqref{eq:K(r)}, the phase satisfies
$\Phi'(z)=-K(z)/(zG(z))$ in a neighborhood of the positive real axis.
A real Newton iteration gives the binary64 center
$\bar z\approx16.336360859301632$
(hexadecimal representation \texttt{4030561bbeca5adf}).
We apply Theorem~\ref{thm:newton_kantorovich} with $g=K$, $a=1/K'(\bar z)$, and $r_*=10^{-4}$.
Algorithm~1, with local quadrature tolerances $10^{-16}$ and $10^{-6}$,
respectively, gives
\[
 K(\bar z)\in 10^{-15}[-1.709,\,7.780],\qquad
 K'(\bar z)\in 10^{-3}[-2.401650,\,-2.398435].
\]
With local tolerance $10^{-7}$ on the disk $B_{r_*}(\bar z)$, we obtain
$\sup_{z\in B_{r_*}(\bar z)}|K''(z)|<3.578\cdot10^{-4}$.
In particular, $K'(\bar z)\ne0$. Substituting the full interval enclosures
into the bounds of Theorem~\ref{thm:newton_kantorovich} gives $Y\le3.244\cdot10^{-12}$ and $Z\le0.14916$.
At $d=3.245\cdot10^{-12}$ these bounds give
\[
 p(d)\le 3.244\cdot10^{-12}+0.14916d^2-d<-9.99\cdot10^{-16}.
\]
Thus $K$ has a zero in $B_d(\bar z)$. For $T(z)=z-aK(z)$ we have
$T'(\bar z)=0$ and $|T'(z)|\le Zr_*<1.492\cdot10^{-5}$ throughout
$B_{r_*}(\bar z)$. Hence this larger disk contains at most one fixed
point of $T$. Conjugation preserves both the disk and the zero set of
$K$, so the zero $r_0$ is real. Using the unrounded bounds in the
smaller-root formula
\[
 r_-=\frac{2Y}{1+\sqrt{1-4YZ}}
\]
gives $|r_0-\bar z|\le r_-<3.244\cdot10^{-12}$.
Indeed, $T$ maps the closed disk of radius $r_-$ about $\bar z$ into
itself and is a contraction there. The real projection of the validated
disk gives the enclosure in Lemma~\ref{lemma:saddlepoint}.

On the resulting real saddle interval, Algorithm~1 with local tolerance
$10^{-15}$ gives
\[
 G(r_0)\in[0.2819774954734,\,0.2819774954736],\qquad
 K'(r_0)\in[-0.002400052291009,\,-0.002400052290839].
\]
At the zero of $K$ we therefore have
\begin{equation}\label{eq:omega_K}
\omega=\Phi''(r_0)=-\frac{K'(r_0)}{r_0G(r_0)}>0.
\end{equation}
Substitution in \eqref{eq:omega_K} gives the stated enclosure for $\omega$.
The remaining constants follow from
\begin{equation}\label{eq:validated_constants}
\rho=\frac{1}{r_0G(r_0)^2},\qquad
C=\frac{1}{\sqrt{-8\pi r_0G(r_0)K'(r_0)}}.
\end{equation}
Interval evaluation using the full enclosures gives the bounds for
$\rho$ and $C$ in Theorem~\ref{thm:main}. It also gives $r_0^2\rho<205.460$
and $100\rho<76.987$. Together with $r_0>1$, these verify the
endpoint inequalities used in Theorem~\ref{thm:bound} and Remark~\ref{rem:nic-upper}.
\end{proof}

\subsection{Proof of Lemma \ref{lemma:deform} (deforming the contour)}

\begin{proof}[Proof of Lemma \ref{lemma:deform}]
Recall $H=1/G$ from \eqref{eq:H} and the integral for $G$ in \eqref{eq:Gdefn}.
For $0<x<1$, the integrand
\be\label{eq:integrand}
h_x(r):=\frac{1}{\sqrt{(x^4/4)r^2 + (2x-x^2)r+1}},
\ee
viewed as an analytic function of $r$,
has a branch cut along the interval $[a_x,b_x]$ on the negative real axis, where
$$a_x = \frac{-4+2x-4\sqrt{1-x}}{x^3} , \quad b_x = \frac{-4+2x+4\sqrt{1-x}}{x^3}$$
are the two roots of the quadratic (in $r$) expression appearing inside the square root sign in \eqref{eq:integrand}.
The function $h_x(r)$ has a single-valued analytic branch defined everywhere outside this branch cut.  For $0<x<1$, we have $a_x<b_x<0$. At the endpoints, $h_0(r)=1$ and $h_1(r)=(1+r/2)^{-1}$.  As $x \rightarrow 0$, we have $a_x, b_x \rightarrow -\infty$, and as $x \rightarrow 1$ we have $a_x,b_x \rightarrow -2$.  Differentiating $b_x$ with respect to $x$ we obtain
\be\label{eq:Dbx}
\frac{d }{dx} b_x = \frac{-12+10x+(12-4x)\sqrt{1-x}}{x^4 \sqrt{1-x}}.
\ee
Making the substitution $u=\sqrt{1-x}$, we notice that the numerator of \eqref{eq:Dbx} can be factored as
$$4u^3-10u^2+8u-2 = (u-1)^2 (4u-2).$$
Hence, $b_x$ has a unique critical point in the interval $x \in (0,1)$ at $x=3/4$, where $b_x$ attains its global maximum
\be\label{eq:maxbx}
\max_{0<x\leq1} b_x = b_x \big\rvert_{x=3/4} = -\frac{32}{27}.
\ee
We obtain a branch cut for $H(r)$ by taking the union, over $0<x\leq1$, of the branch cuts of the integrand $h_x(r)$.  This results in a branch cut along the interval $(-\infty,-32/27]$.

Moreover, rewriting $h_x(r)$ as
\be\label{eq:integrandrewrite}
h_x(r)=\frac{2}{x^2\sqrt{r-a_x}\sqrt{r-b_x}},
\qquad 0<x\leq1,
\ee
(while taking the principal branch of the square root $\sqrt{\cdot}$ which is positive for positive inputs and has a branch cut along the negative real axis)
we notice that the integral in \eqref{eq:Gdefn} does not vanish for points $r$ outside $(-\infty,-32/27]$, and hence there are no additional singularities besides the branch cut.
Indeed, if $r> -32/27$ is real, then we have $\sqrt{r-a_x} >0$ and $\sqrt{r-b_x} > 0$ for all $x \in (0,1)$ which implies $h_x(r)>0$ and therefore $G(r) > 0$. If $\Im r > 0$, then the argument of $\sqrt{r-a_x} \sqrt{r-b_x}$ is the arithmetic mean of the arguments of $r-a_x$ and $r-b_x$.  So, $\Im \left\{ \sqrt{r-a_x} \sqrt{r-b_x} \right\}> 0$ for all $x \in (0,1)$ which implies $\Im h_x(r) < 0$ and  therefore $\Im G(r) < 0$.  Similarly, if $\Im r < 0$, then $\Im G(r) > 0$.

On compact subsets of the slit plane the branches in \eqref{eq:integrandrewrite}
are uniformly bounded for $0\leq x\leq1$ (at $x=0$ take the continuous limit).
Integration therefore gives a holomorphic $G$. Its nonvanishing proves that $H=1/G$
is holomorphic there. The region inside $\Gamma$ lies in $\Re z\geq-1$ and
contains the origin, so Cauchy's theorem permits the stated deformation.

It remains to identify the branch used in the quadrature. For $0<x\leq1$ and
$\Re z\geq-1$,
\[
\Im Q(x,z)=\Im z\,(2x-x^2+x^4\Re z/2),
\qquad 2x-x^2+x^4\Re z/2\geq x/2.
\]
For real $z\geq-1$, $Q(x,z)\geq Q(x,-1)=(1-x)^2+x^4/4>0$.
Since $Q(0,z)=1$, the principal inverse square root of $Q$ is continuous
throughout this region and agrees at $z=0$ with \eqref{eq:integrandrewrite}.
This identifies the branch evaluated by Algorithm~\ref{alg:validated_BY}.
\end{proof}

\subsection{Proof of Lemma~\ref{lemma:main}
(structure of \texorpdfstring{$H$}{H} along the contour \texorpdfstring{$\Gamma$}{Gamma})}
\label{sec:proof_contour_maximum}

\begin{proof}
We combine a validated derivative inequality near the saddle point
with direct validated modulus bounds on the remainder of the contour.
The computations use the rigorous integration routine of
Algorithm~\ref{alg:validated_BY}, as developed in
Section~\ref{sec:BYquadrature}. The necessary enclosures of
$G$, $G'$, and $G''$ are described in
Section~\ref{sec:validated_functions}.

\subsubsection*{Validated local monotonicity near the saddle point}

Let $\boldsymbol R$ be the complex ball containing $r_0$ obtained in
 the proof of Lemma~\ref{lemma:saddlepoint}, and put
$\mathcal R=\boldsymbol R\cap\mathbb R$. In particular,
$r_0\in\mathcal R\subset(0,\infty)$. We prove the local assertion
uniformly for every real $r\in\mathcal R$.

For such an $r$, set
\[
u_r(\theta)=|G(re^{i\theta})|^2,
\qquad z=re^{i\theta}.
\]
Differentiating twice with respect to $\theta$ gives
\begin{equation}\label{eq:second_theta_G}
\begin{aligned}
u_r''(\theta)=2\Bigl(
&|z|^2|G'(z)|^2-\operatorname{Re}\bigl[\overline{G(z)}
\bigl(z^2G''(z)+zG'(z)\bigr)\bigr]
\Bigr).
\end{aligned}
\end{equation}
Since $G(r)$ and $G'(r)$ are real for $r>0$, we also have
$u_r'(0)=0$. Thus, if $G$ is nonzero and
$u_r''(\theta)>0$ on $[0,\alpha]$, then
$|H(re^{i\theta})|=u_r(\theta)^{-1/2}$ is strictly
 decreasing on this interval.

We establish this condition for $\alpha=0.2$. Partition
$[0,\alpha]$ into $N_\theta=100$ closed intervals
$\Theta_j$, with disjoint interiors, and form
\[
\boldsymbol Z_j=\mathcal R\exp(i\Theta_j).
\]
For each $j$, Algorithm~\ref{alg:validated_BY}, applied to the
integrands $g_0,g_1,g_2$ from
Section~\ref{sec:validated_functions}, yields complex interval
enclosures $\boldsymbol G_j$, $\boldsymbol G'_j$, and
$\boldsymbol G''_j$ of $G$, $G'$, and $G''$ throughout
$\boldsymbol Z_j$. The quadrature uses the local tolerance
$\tau=10^{-5}$ and the sixth $x$-derivatives computed by
the automatic differentiation procedure of
Appendix~\ref{sec:automatic_differentiation}.

Evaluating the right-hand side of \eqref{eq:second_theta_G}
with these enclosures gives a real interval $\boldsymbol D_j$
containing $u_r''(\theta)$ for every
$r\in\mathcal R$ and $\theta\in\Theta_j$.
The validation is summarized in Algorithm~\ref{alg:local_monotonicity}.

\begin{algorithm}[H]
\caption{Validated local angular monotonicity}
\label{alg:local_monotonicity}
\begin{algorithmic}[1]
\Require Saddle enclosure $\boldsymbol R$;
$\alpha=0.2$; $N_\theta=100$; $\tau=10^{-5}$
\Ensure A certified lower bound $m>0$ for
$u_r''$ on $\mathcal R\times[0,\alpha]$, or failure
\State Verify $\inf\mathcal R>0$ and construct a covering
$[0,\alpha]=\bigcup_{j=1}^{N_\theta}\Theta_j$
\State $m\gets+\infty$
\For{$j=1,\ldots,N_\theta$}
    \State $\boldsymbol Z_j\gets\mathcal R\exp(i\Theta_j)$
    \For{$q=0,1,2$}
        \State $\boldsymbol G_j^{(q)}\gets
        \Call{ValidatedBY}{g_q,\partial_x^6g_q,Q,\boldsymbol Z_j,\tau}$
    \EndFor
    \State Set $\boldsymbol G_j=\boldsymbol G_j^{(0)}$,
    $\boldsymbol G'_j=\boldsymbol G_j^{(1)}$,
    $\boldsymbol G''_j=\boldsymbol G_j^{(2)}$
    \If{$\inf|\boldsymbol G_j|\leq0$}
        \State \textbf{fail} \Comment{Nonvanishing not certified}
    \EndIf
    \State Evaluate \eqref{eq:second_theta_G} on
    $(\boldsymbol Z_j,\boldsymbol G_j,
     \boldsymbol G'_j,\boldsymbol G''_j)$
    \Statex \quad to obtain the real interval $\boldsymbol D_j$
    \State $d_j\gets\inf\boldsymbol D_j$
    \If{$d_j\leq0$}
        \State \textbf{fail} \Comment{Strict positivity not certified}
    \EndIf
    \State $m\gets\min\{m,d_j\}$
\EndFor
\State \Return $m$
\end{algorithmic}
\end{algorithm}

On the 100 angular panels covering $[0,0.2]$, Algorithm~2 gives
\[
 \min_j\inf |G_j|>0.2817764,\qquad
 m=\min_j\inf D_j>0.00925148 .
\]
Both estimates hold uniformly for real radii in the validated saddle interval. 
Since $u_r'(0)=0$, it follows that
\[
 u_r'(\theta)=\int_0^\theta u_r''(t)\,dt
       \ge m\theta>0,\qquad 0<\theta\le0.2.
\]
Therefore $|H(re^{i\theta})|$ is strictly decreasing on
$[0,\alpha]$, for all $r\in\mathcal R$, and in particular
for $r=r_0$. By complex conjugation symmetry, it is strictly
increasing on $[-\alpha,0]$. Since $|z|=r_0$ on the
circular arc, the same strict monotonicity away from $r_0$
holds for $|H(z)^2/z|$ on the local circular portion of $\Gamma$.

\subsubsection*{Validated bounds on the remainder of the contour}

Write
\begin{equation}\label{eq:contour_phase_modulus}
F(z)=\frac{H(z)^2}{z}=\frac{1}{zG(z)^2}.
\end{equation}
By Lemma~\ref{lemma:deform}, the contour $\Gamma$ consists of
the circular arc $|z|=r_0$, $\operatorname{Re}z\geq-1$,
and the vertical segment $\operatorname{Re}z=-1$ connecting
its endpoints. Put
\begin{equation}\label{eq:contour_geometry}
\theta_*=\arccos\!\left(-\frac{1}{r_0}\right),
\qquad b_*=\sqrt{r_0^2-1},
\qquad \alpha=0.2.
\end{equation}
In view of conjugation symmetry, it suffices to examine the
upper portion of $\Gamma$. The part not covered by the local
monotonicity calculation is the union of
\begin{equation}\label{eq:contour_outer_pieces}
\begin{aligned}
\Gamma_{\mathrm{arc}}^+
 &=\{r_0e^{i\theta}:\alpha\leq\theta\leq\theta_*\},\\
\Gamma_{\mathrm{vert}}^+
 &=\{-1+iy:0\leq y\leq b_*\}.
\end{aligned}
\end{equation}
The local arc is
$\Gamma_{\mathrm{loc}}^+
=\{r_0e^{i\theta}:0\leq\theta\leq\alpha\}$.
Figure~\ref{fig:contour_decomposition} illustrates this decomposition.

\begin{figure}[t!]
\centering
\includegraphics[width=0.88\linewidth]{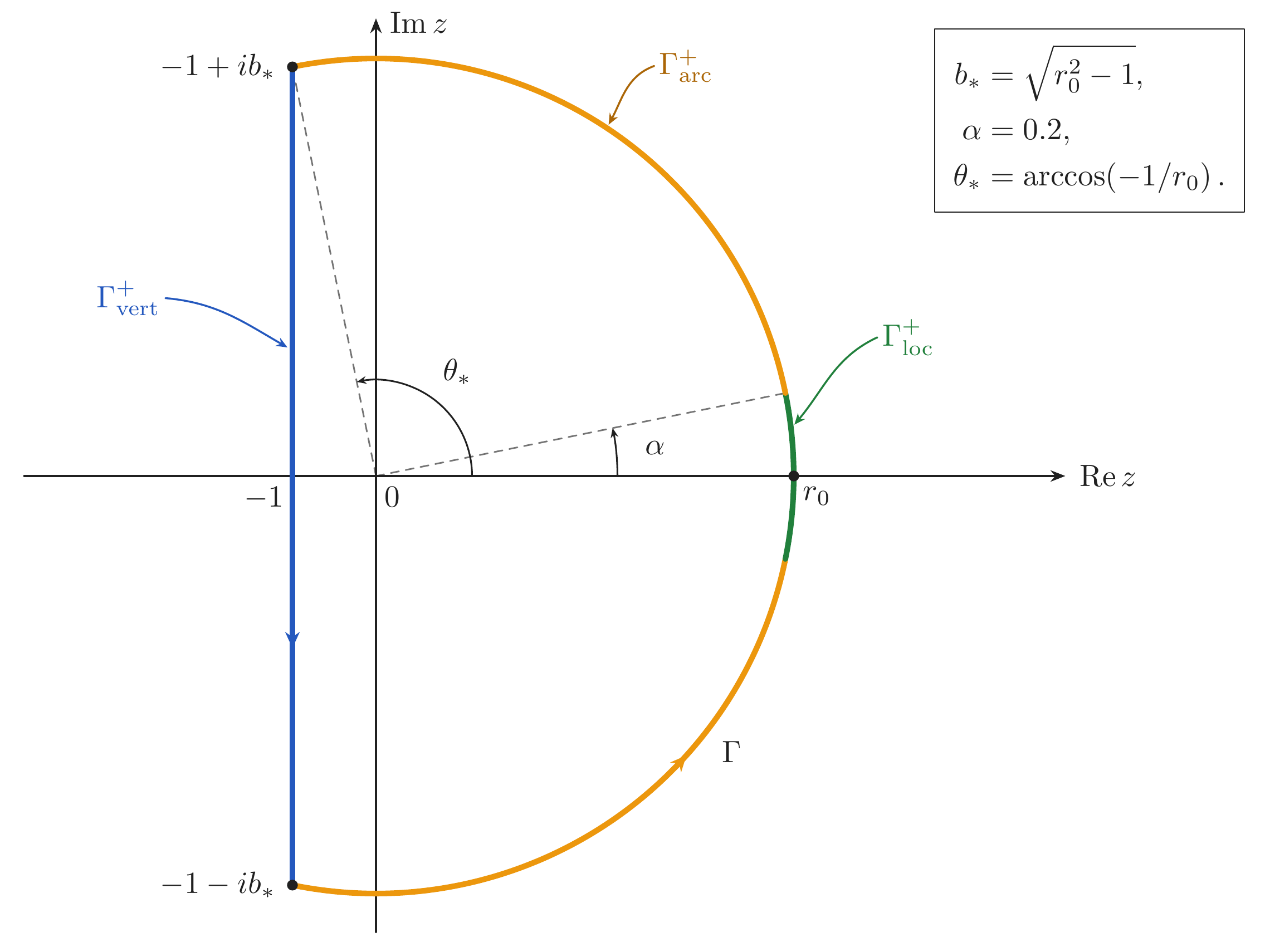}
\caption{Schematic decomposition of $\Gamma$ into the local
circular arcs (green), the remaining circular arcs (orange),
and the vertical segment (blue). The upper pieces are
specified in \eqref{eq:contour_outer_pieces}; the lower pieces
follow by complex conjugation. The diagram is not to scale.}
\label{fig:contour_decomposition}
\end{figure}

We compare a validated upper bound on $|F|$ over each of
these two pieces with a validated lower bound at the saddle.
Let $M_0$ be the lower endpoint of the full interval enclosure of
$\rho$ computed in Section~\ref{firstlemmavalidation}. Then
\begin{equation}\label{eq:saddle_modulus_lower_bound}
0<M_0\leq |F(r_0)|
=\frac{1}{r_0G(r_0)^2}.
\end{equation}
For an interval $T$ of angular parameters, we enclose the
corresponding circular arc by
$\boldsymbol Z=\mathcal R\exp(iT)$ and obtain
an interval enclosure $\boldsymbol G\supseteq G(\boldsymbol Z)$.
When $0\notin\boldsymbol G$, a rigorous upper bound is
\begin{equation}\label{eq:contour_arc_bound}
|F(r_0e^{i\theta})|
\leq
\sup\left(\frac{1}{\mathcal R\,|\boldsymbol G|^2}\right),
\qquad\theta\in T.
\end{equation}
On the vertical segment, for a parameter interval $T$,
we set $\boldsymbol Z=-1+iT$. The analogous bound is
\begin{equation}\label{eq:contour_vertical_bound}
|F(-1+iy)|
\leq
\sup\left(\frac{1}{|\boldsymbol Z|\,|\boldsymbol G|^2}\right),
\qquad y\in T,
\end{equation}
where $\boldsymbol G\supseteq G(\boldsymbol Z)$.
Notice that the factor $|\boldsymbol Z|$ is essential on
the vertical segment: unlike the circular arc, $|z|$ is
not constant there.

The exact endpoints $\theta_*$ and $b_*$ depend on the
validated saddle point. We therefore use interval arithmetic
to obtain upper bounds
\[
\overline\theta_*\geq
\sup_{r\in\mathcal R}\arccos(-1/r),
\qquad
\overline b_*\geq
\sup_{r\in\mathcal R}\sqrt{r^2-1}.
\]
Thus the fixed parameter intervals
$[\alpha,\overline\theta_*]$ and $[0,\overline b_*]$
cover the actual outer arc and upper vertical segment,
respectively. These intervals are subdivided until each
panel has a certified upper bound strictly below $M_0$.
The complete test is summarized in
Algorithm~\ref{alg:global_contour_validation}.

\begin{algorithm}[!htbp]
\caption{Validated modulus bounds on the nonlocal contour}
\label{alg:global_contour_validation}
\begin{algorithmic}[1]
\Require Positive saddle interval $\mathcal R$, certified saddle bound $0<M_0\leq\rho$,
$\alpha=0.2$, local quadrature tolerance $\tau>0$
\Ensure Certified bounds $U_{\mathrm{arc}},U_{\mathrm{vert}}$
with $\max(U_{\mathrm{arc}},U_{\mathrm{vert}})<M_0$, or failure
\State Compute outward-rounded upper bounds
$\overline\theta_*$ and $\overline b_*$
\For{$(\nu,J)$ in
$\{(\mathrm{arc},[\alpha,\overline\theta_*]),
(\mathrm{vert},[0,\overline b_*])\}$}
    \State Construct a finite initial partition $\mathcal P$ of $J$
    \State $U_\nu\gets0$
    \While{$\mathcal P$ is nonempty}
        \State Remove a parameter interval $T$ from $\mathcal P$
        \If{$\nu=\mathrm{arc}$}
            \State $\boldsymbol Z\gets\mathcal R\exp(iT)$;
            $\boldsymbol d\gets\mathcal R$
        \Else
            \State $\boldsymbol Z\gets-1+iT$;
            $\boldsymbol d\gets|\boldsymbol Z|$
        \EndIf
        \State Attempt to enclose $G(\boldsymbol Z)$ by $\boldsymbol G$ using $\Call{ValidatedBY}{g_0,\partial_x^6g_0,Q,\boldsymbol Z,\tau}$
        \If{quadrature succeeds and $\inf|\boldsymbol G|>0$}
            \State $U\gets\sup\bigl(1/(\boldsymbol d|\boldsymbol G|^2)\bigr)$
        \Else
            \State $U\gets+\infty$
        \EndIf
        \If{$U<M_0$}
            \State $U_\nu\gets\max\{U_\nu,U\}$
        \Else
            \State Bisect $T$ and insert both children in $\mathcal P$
            \Statex \quad (or report failure if refinement cannot continue)
        \EndIf
    \EndWhile
\EndFor
\State Verify $\max\{U_{\mathrm{arc}},U_{\mathrm{vert}}\}<M_0$
\State \Return $(U_{\mathrm{arc}},U_{\mathrm{vert}})$
\end{algorithmic}
\end{algorithm}

Algorithm~\ref{alg:global_contour_validation} starts with 128 parameter panels on each nonlocal piece
and uses a local quadrature tolerance of $10^{-6}$. On the outer arc,
12 bisections result in 140 accepted panels. On the vertical segment,
all 128 initial panels are accepted. The resulting bounds are
\[
 M_0>0.76986714192,\qquad U_{\mathrm{arc}}<0.76982459115,\qquad
 U_{\mathrm{vert}}<0.65571077019 .
\]
In particular, the two strict comparisons have margins
$M_0-U_{\mathrm{arc}}>4.2550\cdot10^{-5}$ and
$M_0-U_{\mathrm{vert}}>0.114156$. Thus
\[
|F(z)|<|F(r_0)|,
\qquad z\in\Gamma_{\mathrm{arc}}^+
\cup\Gamma_{\mathrm{vert}}^+.
\]

\paragraph{Completion of the proof.}

The local monotonicity argument gives
$|F(z)|<|F(r_0)|$ on the two local circular arcs,
except at $z=r_0$. The positive margins
$M_0-U_{\mathrm{arc}}$ and $M_0-U_{\mathrm{vert}}$ give the same
strict inequality on the upper outer arc and upper
vertical segment. Since
$H(\overline z)=\overline{H(z)}$ on the domain of
analyticity established in Lemma~\ref{lemma:deform},
the lower outer arc and lower vertical segment satisfy
the same bounds. These pieces exhaust $\Gamma$.
Consequently,
\[
\left|\frac{H(z)^2}{z}\right|
<\frac{H(r_0)^2}{r_0},
\qquad z\in\Gamma\setminus\{r_0\}.
\]
Thus $r_0$ is the unique global maximizer of $|H(z)^2/z|$
on $\Gamma$, and the asserted strict local monotonicity
has already been established. This proves
Lemma~\ref{lemma:main}.
\end{proof}

\section{Acknowledgments}
The third author acknowledges support from the Simons Foundation grant 712397. 
The fourth author was partially supported by National Science Foundation grant DMS - 2307987.
We thank Alexandra Epstein for creating Figure \ref{fig:morse-tree} that we also used as a model for creating Figure \ref{fig:torus-morse-graph}.

\section{Declaration of use of generative AI}\label{sec:AI}

We used OpenAI's ChatGPT (GPT-6) to audit the computer-assisted proof
and review the manuscript. The audit identified several minor issues
and helped us clarify the exposition.  However, we want to stress that the starting
point for this audit was an already correct computer-assisted proof of the theorem.
Moreover, the theorem had been proved (using a method based on 
validated Taylor integration of the integrals, and 
a different implementation) in the Ph.D. dissertation of the first author.
ChatGPT also suggested how to
compare Morse graphs of different genera by inserting and cutting
cycles. This idea led to the combinatorial proof of the sandwich
estimate (Theorem~\ref{thm:genus-sandwich}), from which we deduced
the fixed-genus asymptotic estimates from the sphere case.  The authors take full 
responsibility for the proofs, the code, and the final text.

\appendix

\section{Formulas and estimates} \label{appendix:formulasEstimates}
For real $r>4$, let us write $D(r,x) = x^4  r^2 + 4x(2-x)r + 4$.
Then
\[K(r) = \int_0^1 \frac{8-2r^2x^4}{D(r,x) ^{3/2}}\,dx.\]
We have
\begin{align*}
|K(r)| &\leq \int_0^1 \frac{8+2r^2x^4}{D(r,x)^{3/2}}\,dx \\
&\leq \int_0^1 \frac{2}{D(r,x)^{1/2}}\,dx \\
&\leq \int_0^1 1 \,dx \\
&=1.
\end{align*}

Recall
\[K'(r) = \int_0^1 \frac{-4rx^4}{D(r,x)^{3/2}}- 3\frac{(4-r^2x^4)E(r,x)}{D(r,x)^{5/2}}\,dx ,\]
where $E(r,x) = 2rx^4+4x(2-x)$.

We have
\be\label{eq:KpEst1}
    |K'(r)| \leq \int_0^1 \frac{4rx^4}{D(r,x)^{3/2}}+ 3\frac{(4+r^2x^4)E(r,x)}{D(r,x)^{5/2}}\,dx.
\ee
Since $r>4$, we have $4rx^4 \leq r^2 x^4 \leq x^4r^2+4x(2-x)r+4 = D(r,x)$, which implies
\begin{align*}
  \frac{4rx^4}{D(r,x)^{3/2}} &\leq \frac{1}{D(r,x)^{1/2}} \\
  &\leq \frac{1}{2}.
\end{align*}
Since $4+r^2x^4 \leq x^4r^2+4x(2-x)r+4$ and $E(r,x) = 2rx^4+4x(2-x)\leq D(r,x)$, we have
\begin{align*}
  3\frac{(4+r^2x^4)E(r,x)}{D(r,x)^{5/2}} &\leq \frac{3}{D(r,x)^{1/2}} \\
  &\leq \frac{3}{2}.
\end{align*}
Combining these with \eqref{eq:KpEst1} we obtain
\be
    |K'(r)| \leq \int_0^1 \frac{1}{2}+ \frac{3}{2}\,dx \leq 2.
\ee
We have
\[K''(r) = \int_0^1 \frac{-4x^4}{D(r,x)^{3/2}} + 3\frac{4rx^4 E(r,x)-2x^4(4-r^2x^4)}{D(r,x)^{5/2}}+ \frac{15(4-r^2x^4) E(r,x)^2}{2D(r,x)^{7/2}}\,dx .\]
\be
|K''(r)| \leq \int_0^1 \frac{4x^4}{D(r,x)^{3/2}} + 3\frac{4rx^4E(r,x)+2x^4(4+r^2x^4)}{D(r,x)^{5/2}}+ 15\frac{(4+r^2x^4)E(r,x)^2}{2D(r,x)^{7/2}}\,dx.
\ee
Using that each of the expressions $4x^4$, $4rx^4$, $E(r,x)$, and $4+r^2x^4$
is at most $D(r,x)$, and using again $D(r,x) \geq 4$ we obtain
\be
|K''(r)| \leq \int_0^1 \frac{1}{2} + 3\left(\frac{1+1/2}{2} \right) + \frac{15}{4} \,dx = \frac{13}{2}.
\ee

\section{Plots}
\begin{figure}[H]
\centering
\includegraphics[width=0.5\linewidth]{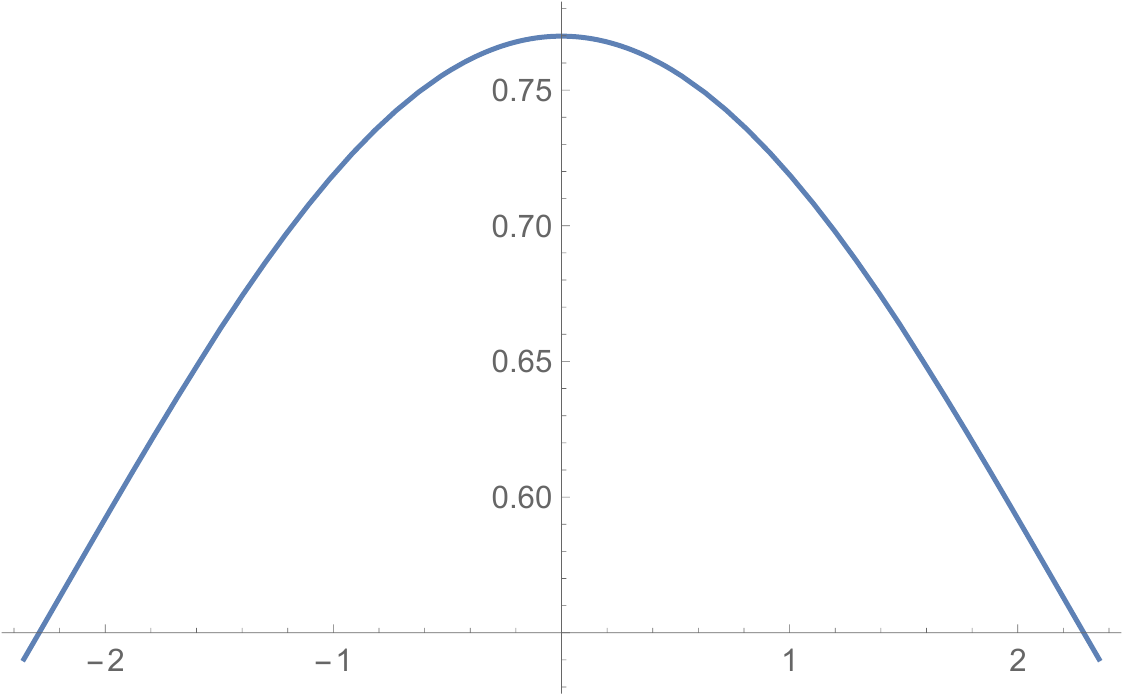}
\caption{The modulus of $H(z)^2/z$ along the arc of the circle $|z|=r_0$ with $-3\pi/4< \arg z <3\pi/4$. The circular part of $\Gamma$ uses $|\arg z|\leq\theta_*$.}
\label{fig:AbsH}
\end{figure}

\begin{figure}[H]
\centering
\includegraphics[width=0.5\linewidth]{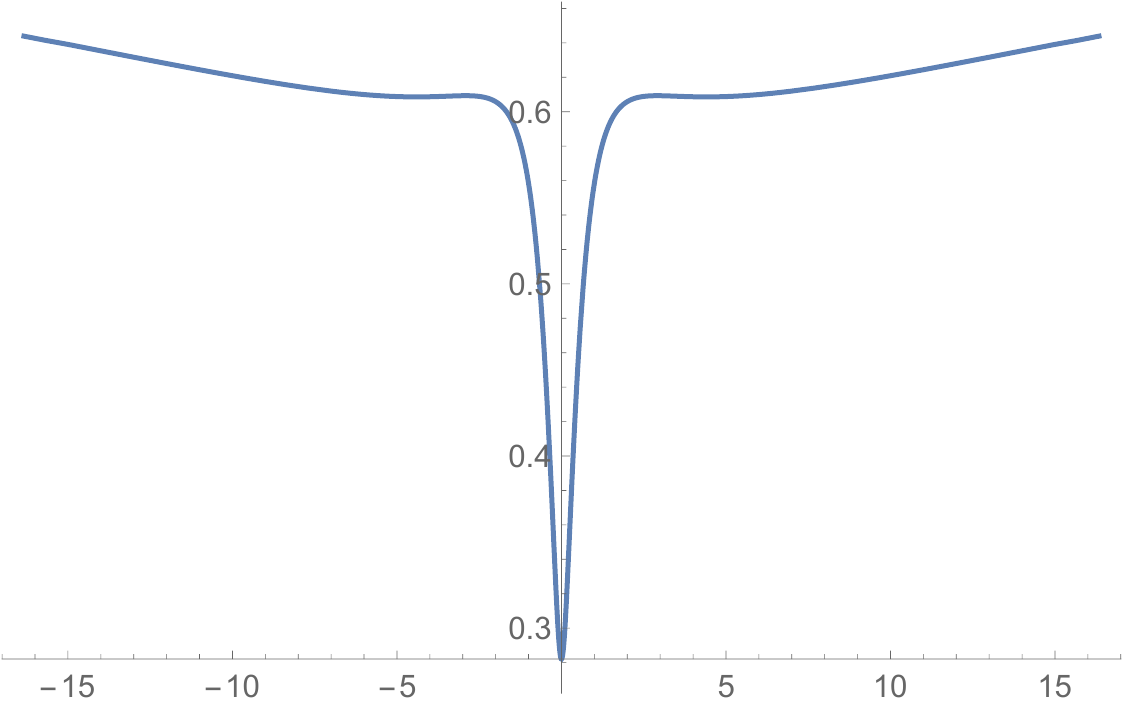}
\caption{The modulus of $H(z)^2/z$ along the vertical line segment $[-1-i r_0 ,-1+ i r_0 ]$. The chord of $\Gamma$ uses $|\operatorname{Im}z|\leq\sqrt{r_0^2-1}$.}
\label{fig:AbsHline}
\end{figure}

Figures~\ref{fig:AbsH} and~\ref{fig:AbsHline} illustrate the modulus on
the circle and the vertical line containing the two pieces of $\Gamma$.
The validated bounds on the contour are given in Section~\ref{sec:proof_contour_maximum}.

\section{Automatic differentiation for the integrands}
\label{sec:automatic_differentiation}

The validated Birkhoff--Young integration algorithm,
Algorithm~\ref{alg:validated_BY}, requires rigorous bounds
on the sixth derivative of each integrand with respect to
the integration variable $x$. While these derivatives can
be calculated symbolically, the resulting expressions are
large and computationally expensive to evaluate using
interval arithmetic. We instead employ a Taylor-mode
automatic differentiation procedure, which computes the
required derivatives using a short algebraic recurrence.

Recall from \eqref{eq:Gdefn} and \eqref{eq:K(r)} that
\[
G(z)=\int_0^1 Q(x,z)^{-1/2}\,dx,
\qquad
K(z)=\int_0^1 P(x,z)Q(x,z)^{-3/2}\,dx,
\]
where
\[
Q(x,z)=1+(2x-x^2)z+\frac{x^4z^2}{4},
\qquad
P(x,z)=1-\frac{x^4z^2}{4}.
\]
The integrands required for evaluating
$G,G',G''$ and $K,K',K''$ can all be written
in the form
\begin{equation}\label{eq:AD_general_integrand}
f(x,z)=A(x,z)Q(x,z)^{-s},
\end{equation}
where $s$ is a positive half-integer and $A$ is a
polynomial in $x$ and $z$.

More explicitly, the six integrands are
\begin{align*}
g_0(x,z)&=Q^{-1/2},\\
g_1(x,z)&=-\frac12 Q_z Q^{-3/2},\\
g_2(x,z)&=
\left(\frac34 Q_z^2-\frac12 QQ_{zz}\right)Q^{-5/2},\\
k_0(x,z)&=P Q^{-3/2},\\
k_1(x,z)&=
\left(P_zQ-\frac32 PQ_z\right)Q^{-5/2},\\
k_2(x,z)&=
\left(
P_{zz}Q^2-3P_zQQ_z
-\frac32 PQQ_{zz}
+\frac{15}{4}PQ_z^2
\right)Q^{-7/2},
\end{align*}
where all functions on the right-hand side are evaluated
at $(x,z)$, and subscripts denote partial differentiation.
Thus
\[
G^{(j)}(z)=\int_0^1 g_j(x,z)\,dx,
\qquad
K^{(j)}(z)=\int_0^1 k_j(x,z)\,dx,
\qquad j=0,1,2.
\]

We now describe the automatic differentiation procedure.
Fix $x$ and $z$, and introduce a formal variable $t$.
Since $Q$ is a polynomial of degree four in $x$, we have
\begin{equation}\label{eq:AD_Qexpansion}
Q(x+t,z)=\sum_{j=0}^4 q_j(x,z)t^j,
\end{equation}
with coefficients
\[
q_0 = Q(x,z), \quad 
q_1 = (2-2x)z+x^3z^2, \quad
q_2 = -z+\frac32 x^2z^2, \quad 
q_3 = xz^2, \quad 
q_4 = \frac14 z^2.
\]

For a fixed exponent $s$, write
\[
Q(x+t,z)^{-s}=\sum_{n=0}^{\infty}u_nt^n.
\]
Differentiating this identity with respect to $t$ gives
\[
Q\frac{d}{dt}(Q^{-s})=-sQ'Q^{-s}.
\]
Comparison of coefficients yields
\begin{equation}\label{eq:AD_recurrence}
\begin{aligned}
u_0 &= q_0^{-s},\\
u_n &=
-\frac{1}{nq_0}
\sum_{j=1}^{\min\{4,n\}}
\bigl(n+(s-1)j\bigr)q_j u_{n-j},
\qquad n\geq 1.
\end{aligned}
\end{equation}
In particular, only six steps of this recurrence
are required to evaluate the sixth derivative.

To include the polynomial numerator in
\eqref{eq:AD_general_integrand}, write
\[
A(x+t,z)=\sum_{j\geq 0}a_jt^j.
\]
Multiplication of the two Taylor expansions gives
\[
f(x+t,z)=
\left(\sum_{j\geq 0}a_jt^j\right)
\left(\sum_{n\geq 0}u_nt^n\right).
\]
Consequently,
\begin{equation}\label{eq:AD_sixth_derivative}
\frac{\partial^6 f}{\partial x^6}(x,z)
=
6!\sum_{j=0}^6 a_j u_{6-j}.
\end{equation}

Equations~\eqref{eq:AD_recurrence} and
\eqref{eq:AD_sixth_derivative} provide the sixth
derivatives of all six integrands using only a small
number of algebraic operations. The polynomial
coefficients $a_j$ are computed by ordinary truncated
polynomial arithmetic, retaining terms through degree
six. Thus, the method does not require explicit
symbolic expansion of the sixth derivatives.

We emphasize that these formulas are exact algebraic
identities, rather than finite-difference approximations
or truncated numerical Taylor approximations.
In our MATLAB implementation, 

\noindent \texttt{defineFunctions\_ArnoldProblem\_vectorized\_intval.m},

\noindent all arithmetic operations are vectorized and are
compatible with INTLAB. Evaluating the recurrence
using complex interval arithmetic therefore produces
rigorous enclosures of the sixth derivatives, provided
the denominators are bounded away from zero and the
chosen analytic branch is valid.
The latter condition is verified by the square-root
branch test in Algorithm~\ref{alg:validated_BY}, as
described in \eqref{eq:sqrt_branch_condition}.

\end{document}